\documentclass[11pt,a4paper]{amsart}
\usepackage[T1]{fontenc}
\usepackage[utf8]{inputenc}
\usepackage{lmodern}
\usepackage{amsmath,amssymb,amsthm,mathtools}
\usepackage{booktabs}
\usepackage[margin=2.6cm]{geometry}
\usepackage[hidelinks]{hyperref}
\usepackage{enumitem}
\usepackage{graphicx}
\newtheorem{theorem}{Theorem}[section]
\newtheorem{proposition}[theorem]{Proposition}

\newtheorem{corollary}[theorem]{Corollary}
\theoremstyle{definition}
\newtheorem{definition}[theorem]{Definition}
\newtheorem{example}[theorem]{Example}
\newtheorem{algorithm}[theorem]{Algorithm}
\theoremstyle{remark}
\newtheorem{remark}[theorem]{Remark}

\newcommand{\Z}{\mathbb{Z}}
\newcommand{\Q}{\mathbb{Q}}
\newcommand{\R}{\mathbb{R}}
\newcommand{\C}{\mathbb{C}}
\newcommand{\PP}{\mathbb{P}}
\newcommand{\GL}{\mathrm{GL}}
\newcommand{\SL}{\mathrm{SL}}
\newcommand{\PGL}{\mathrm{PGL}}
\newcommand{\SO}{\mathrm{SO}}
\newcommand{\Red}{\mathrm{Red}}
\newcommand{\Cl}{\mathrm{Cl}}
\newcommand{\OK}{\mathcal{O}_K}
\newcommand{\Mn}{\mathcal{M}_n}
\newcommand{\Hess}{\mathrm{Hess}}
\DeclareMathOperator{\Ree}{Re}
\DeclareMathOperator{\Imm}{Im}

\title[Gauss reduction in degree $n$]{Gauss reduction in degree $n$:\\ the action of $\GL_n(\Z)$ on the points of ideals\\ and class numbers of fields of degree $3$, $4$ and $5$}
\author{Soufiane Mezroui}
\email{smezroui@uae.ac.ma}
\address{ ELITT-Lab, ESTTe T\'etouan, Universit\'e Abdelmalek Essa\^adi, Morocco}
\date{December 13, 2026}

\providecommand{\G}{\mathbb{G}}\providecommand{\PGL}{\mathrm{PGL}}\providecommand{\Gal}{\operatorname{Gal}}\providecommand{\disc}{\operatorname{disc}}\providecommand{\cO}{\mathcal{O}}\providecommand{\Res}{\mathrm{Res}}
\begin{document}

\begin{abstract}
For a number field $K$ of degree $n$, the bases of an ideal give points of $\PP^{n-1}(\R)^{r_1}\times(\PP^{n-1}(\C)\smallsetminus\PP^{n-1}(\R))^{r_2}$ on which $\GL_n(\Z)$ acts with the ideal classes as orbits; when the unit group is infinite no fundamental domain selects one point per class. We make Hermite's continual reduction (Hermite 1851--54, Charve 1880, Stouff 1903) effective in every degree with Minkowski's fundamental domain. The reduced points of an ideal are explicit elements of $K^{n-1}$, depend only on its class, satisfy a linear criterion, and $h_K$ is the number of their sets among ideals of norm at most the Minkowski bound; in unit rank one the cell exits are in closed form, and choosing on each torus the point of largest first minimum gives one reduced point per class, as in Gauss's definite case. The number of reduced points of a class is given exactly by the continued fraction for real quadratic fields. Finally the reduction is deduced from the zigzag flag domain of $\SL_n(\R)$: at the CM point of a class the Pl\"ucker exhaustion is $\prod_k\|\omega_k(b)\|\,\|\omega_k(b^*)\|$, a geodesically convex Kempf--Ness function which gives back Gauss's $a+c$ for $n=2$; we prove existence, finiteness and a certified algorithm.
\end{abstract}

\maketitle
\tableofcontents

\section{Introduction}\label{sec:intro}

\subsection{Gauss's case}
Let $K=\Q(\sqrt{D})$ be an imaginary quadratic field of discriminant $D<0$. A primitive ideal of $\OK$ can be written
\[
I=\Z a+\Z\,\frac{b+\sqrt D}{2},\qquad b^2\equiv D \pmod{4a},
\]
and to it are attached the form $ax^2+bxy+cy^2$, with $b^2-4ac=D$, and the point
\[
z_I=\frac{b+\sqrt D}{2a}\in\mathcal H .
\]
Two ideals are equivalent if and only if their points are $\SL_2(\Z)$-equivalent:
\[
z_{I'}=\frac{a'z_I+b'}{c'z_I+d'} .
\]
The fundamental domain $\{|\Ree z|\le\tfrac12,\ |z|\ge1\}$ selects one point in each class, and the class number is the number of reduced points, that is, of forms with $|b|\le a\le c$. For $D>0$, each class gives a finite cycle of reduced forms, and the period of the cycle gives the fundamental unit.

\subsection{Two faces of Gauss's reduction}
Gauss's reduction can be read in two ways. Arithmetically, a reduced ideal is one in which the smallest positive integer is a relative minimum; for real quadratic fields this gives the cycles of the continued fraction. Buchmann~\cite{Buchmann87} generalised this arithmetic reduction to all number fields. Geometrically, a reduced form is one whose point lies in the fundamental domain of $\SL_2(\Z)$ on the upper half-plane. This paper generalises the geometric reduction: the points of the ideals, the action of $\GL_n(\Z)$, a fundamental domain in a product of projective spaces, and the reduced points as the places where the torus of the class crosses this domain. For $n=2$ and imaginary quadratic fields the two coincide with Gauss's reduction. For real quadratic fields they already differ: Buchmann's reduced ideals follow the regular continued fraction, while our reduced points follow the crossings of the geodesic with the fundamental domain, and their number is given exactly by the continued fraction: $L=2\sum a_k+\ell-e_2-2e_3$, where $e_2,e_3$ count the elliptic points on the closed geodesic (Theorem~\ref{thm:cf}). In higher degree the two reductions remain different (\S\ref{sec:buchmann}).

For $n=2$ the geometric face is classical. Artin and Hedlund coded geodesics on the modular surface by continued fractions; Series~\cite{Series} showed that the cutting sequence of a geodesic in the Farey tessellation is $L^{a_1}R^{a_2}\cdots$, the regular continued fraction of its endpoints; Katok~\cite{Katok85,Katok96} developed the reduction theory of Fuchsian groups and compared the geometric (Morse) and arithmetic (Gauss) codings, and the survey~\cite{KU} gives the full picture; Moeckel~\cite{Moeckel} studied the geodesic flow on the modular surface with continued fractions; Grabiner and Lagarias~\cite{GL} computed the cutting sequence with respect to the standard fundamental domain. Theorem~\ref{thm:cf} is the corresponding count for the cells of $\GL_2(\Z)$, the $(2,3,\infty)$ triangles.

\subsection{Hermite's continual reduction}\label{subsec:hermite}
The idea of reducing a family of positive forms attached to an indefinite or decomposable form goes back to Hermite. In his memoir on continuous variables~\cite{Hermite51}, a binary form is replaced by a positive ``correspondent'' depending on continuous parameters, reduced for each value; the reduced forms recur periodically and the period gives the solutions of Pell's equation. In~\cite{Hermite54}, for a form decomposable into linear factors $\omega_i$, Hermite uses $\varphi=\sum\lambda_i\,|\omega_i|^2$, which is our form $S_\alpha(w)$, proves the finiteness of classes with a given invariant and states the structure of the group of automorphs (the unit theorem). Charve~\cite{Charve} carried out this programme for cubic irrationalities with Selling's reduction of ternary forms: one parameter and periodic chains of reduced forms when there is one real root (examples $\sqrt[3]3$ and $x^3-2x-5$), and a doubly periodic network of polygons when the three roots are real. Stouff~\cite{Stouff} gave the general definition: a decomposable form is reduced if its associated positive form is reduced for suitable values of the parameters, and proved finiteness. Our reduced points are therefore Hermite's continual reduction, with Minkowski's domain in place of Hermite's or Selling's, applied to the bases of ideals. In modern terms, the space swept by the parameters and the classes is the Arakelov class group of $K$, in which Schoof~\cite{Schoof} described Buchmann's algorithm and Tran~\cite{Tran} studied other notions of reduced divisors.

Each of these works holds a part of the picture: Hermite, Charve and Stouff have the forms and the continual reduction, but neither ideals nor class groups; Buchmann and Schoof have the class group, but an arithmetic reduction by minima and no fundamental domain; Karpenkov~\cite{Karpenkov} has a multidimensional geometric Gauss reduction, for conjugacy classes of matrices; Einsiedler, Lindenstrauss, Michel and Venkatesh~\cite{ELMV2} attach torus orbits to ideal classes, without reduction. To our knowledge, no previous work links the ideal class group, the norm forms and the geometric reduction of Gauss and Dirichlet in a fundamental domain, and none computes class numbers in this way. This is what we do: effective continual reduction in every degree, with Minkowski's domain, the class number read on it, and the study of the number of reduced points.

\subsection{What this paper does}
We follow the same scheme for an arbitrary number field $K$ of degree $n$. The steps are exactly those of Gauss.
\begin{enumerate}[label=(\arabic*)]
\item \emph{From ideals to points} (\S\ref{sec:points}). An ideal $I$ with basis $\alpha=(\alpha_1,\dots,\alpha_n)$ gives one point $x_I$ for each place of $K$: a point of $\PP^{n-1}(\R)$ for a real place, and a point of
\[
D_n=\PP^{n-1}(\C)\smallsetminus\PP^{n-1}(\R)
\]
for a complex place. The group $\GL_n(\Z)$ acts on these points by change of basis, and its orbits are the ideal classes (Theorem~\ref{thm:orbits}). The equivalence equation is the exact analogue of $z'=(az+b)/(cz+d)$ (Corollary~\ref{cor:equation}).
\item \emph{The product of projective spaces and its fundamental domain} (\S\ref{sec:product}). For $n\ge3$, the map
\[
g\mapsto\bigl([c_1+ic_2],[c_2+ic_3],\dots,[c_{n-1}+ic_n]\bigr)
\]
realises $\SL_n(\R)$ as a free orbit in $\PP^{n-1}(\C)^{n-1}$. An explicit formula $S(p_1,\dots,p_{n-1})$ gives the quadratic form attached to the points, and the fundamental domain is the set of points whose form $S$ is Minkowski reduced.
\item \emph{Reduced points} (\S\ref{sec:reduced}). A reduced point of an ideal is an explicit element $z=(\beta_2/\beta_1,\dots,\beta_n/\beta_1)$ of $K^{n-1}$, where $\beta$ is a basis of the ideal whose form is reduced at some instant of the torus of the class. Reducedness is a system of linear inequalities (Proposition~\ref{prop:linear}).
\item \emph{Class number} (Theorem~\ref{thm:main}). We have
\[
h_K=\#\bigl\{\Red(I)\;:\;I\subseteq\OK,\ N(I)\le M_K\bigr\},
\]
where $M_K$ is the Minkowski bound and $\Red(I)$ the finite set of reduced points of $I$. Distinct classes have no reduced point in common.
\item \emph{Cycles and units} (\S\ref{sec:cycles}). When the unit rank is $1$ (real quadratic, complex cubic, totally complex quartic fields), the reduced points form a cycle. Cell exits are given in closed form (Proposition~\ref{prop:exit}), and the first return of the cycle gives the fundamental unit, $\varepsilon=\beta^{(k)}_1/\beta^{(j)}_1$.
\item \emph{Norm forms} (\S\ref{sec:forms}). The form $F_I(x)=N(\sum x_i\alpha_i)/N(I)$ satisfies
\[
\Hess(F_I)=(-1)^{n-1}(n-1)\,\Delta_K\,F_I^{\,n-2},
\]
which gives back $4ac-b^2=-D$ for $n=2$. Each class corresponds to a cycle of reduced forms.
\item \emph{Comparison with Buchmann} (\S\ref{sec:buchmann}). Buchmann already generalised Gauss's reduction theory to all number fields, with reduced ideals defined by minima. The first vector of our reduced bases is such a minimum, so each reduced point determines one of Buchmann's reduced ideals; our notion is finer and lives in the $\GL_n(\Z)$ picture.
\item \emph{Direct enumeration} (\S\ref{sec:direct}). Every reduced point comes from an integral ideal of norm at most $(\gamma_n/n)^{n/2}\sqrt{|\Delta_K|}$, which is Gauss's $a\le\sqrt{|D|/3}$ for $n=2$. All reduced points of $K$ are obtained by scanning explicit windows, and $h_K$ is the number of connected components (Theorem~\ref{thm:direct}).
\item \emph{Counting} (\S\ref{sec:counting}). For $n=2$ the number of reduced points of a class is exactly $2\sum a_k+\ell-e_2-2e_3$ (Theorem~\ref{thm:cf}); in particular $T/(hR)$ is unbounded for real quadratic fields.
\item \emph{Summits} (\S\ref{sec:summit}). The point of each torus where the first minimum is maximal gives one reduced point per class, as in Gauss's definite case; diagonal points $(x_I,x_I)$ of the product, in contrast, are never reduced (Proposition~\ref{prop:diagonal}).
\item \emph{Reduction from the flag domain} (\S\ref{sec:flag}). The reduction is deduced from the exhaustion of the flag domain of $\SL_n(\R)$ at the CM point of the class. It is the minimisation of $\|\sigma_\C(b)\|\,\|\sigma_\C(b^*)\|$, the Frobenius norm of the idempotent of the complex place; for $n=2$ it is the minimisation of $a+c$. The function is geodesically convex (Theorem~\ref{thm:convex}), and we prove existence, finiteness and a certified algorithm (Theorem~\ref{thm:flagred}).
\end{enumerate}

\subsection*{Degree $n$, and the recursion}
The reduction is developed for every $n$, with examples in degrees $2$ to $5$. Section~\ref{sec:flagsnminus1} shows that the rational flags of a field of degree $n$, modulo the field, are those of degree $n-1$, and Section~\ref{sec:frame} describes the geometry that the field puts on them: the Hermite frame, whose hyperplanes are the zeros of the index form. In degree $3$ the index form is the Delone--Faddeev form; in degree $4$ it is the resolvent cubic evaluated on the pencil of conics through the frame (Proposition~\ref{prop:quartic}).

\subsection*{Status of the results}
Every statement of the paper is proved; nothing in it is conjectural or only numerically supported.

\subsection{Context}
The basic arithmetic ingredients are classical. The correspondence between ideal classes and decomposable norm forms goes back to Dedekind, Delone--Faddeev and Latimer--MacDuffee. Voronoi computed units of cubic fields by chains of relative minima~\cite{Voronoi}, and Buchmann extended this to arbitrary number fields, explicitly as a generalisation of Gauss's theory of reduced ideals: reduced ideals defined by relative minima, cycles of reduced ideals, the class number as the number of cycles, and units as periods~\cite{Buchmann85,Buchmann87,Buchmann87b}. More recently, reduced ideals of pure cubic fields have been studied by Jacobs~\cite{Jacobs}, following Buchmann's arithmetic reduction by minima rather than a fundamental domain. Our results follow the same scheme with a different notion of reduction. Einsiedler, Lindenstrauss, Michel and Venkatesh studied the periodic torus orbits of $\SL_n(\Z)\backslash\SL_n(\R)$ attached to ideal classes~\cite{ELMV1,ELMV2}. Minkowski reduction along a geodesic is Lagarias's geodesic continued fraction~\cite{Lagarias94}, aimed at Diophantine approximation; Bekki~\cite{Bekki} proved its periodicity for rank-one unit groups. Section~\ref{sec:literature} makes the comparison precise. Buchmann's paper already contains a generalisation of Gauss's theory of reduced ideals to all number fields; to our knowledge, the following is new: a Gauss reduction theory formulated as the action of $\GL_n(\Z)$ on the points of ideals in a product of complex projective spaces, with an explicit fundamental domain in that product, exact reduced points in $K^{n-1}$, a linear criterion for reducedness, and the class number read as the number of sets of reduced points.

\subsection*{Notation}
$K$ is a number field of degree $n$, signature $(r_1,r_2)$ and discriminant $\Delta_K$. Its archimedean places are $p=1,\dots,m$ with $m=r_1+r_2$; the first $r_1$ are real, of local degree $d_p=1$, and the others complex, of local degree $d_p=2$. For each place we fix an embedding $\sigma_p$. The unit rank is $m-1$, and the Minkowski bound is
\[
M_K=\Bigl(\frac4\pi\Bigr)^{r_2}\frac{n!}{n^n}\sqrt{|\Delta_K|}.
\]
For a row vector $\alpha=(\alpha_1,\dots,\alpha_n)\in K^n$ we write $\sigma_p(\alpha)=(\sigma_p(\alpha_1),\dots,\sigma_p(\alpha_n))^{\mathsf T}\in\C^n$. Finally $\mathcal P_n$ denotes the cone of positive definite real symmetric $n\times n$ matrices.

\section{Points of ideals and the fundamental domain}\label{sec:pointsideals}
\subsection{From ideals to points}\label{sec:points}

\subsubsection{The point of an ideal}
\begin{definition}
Let $I$ be a fractional ideal of $K$ and $\alpha=(\alpha_1,\dots,\alpha_n)$ a $\Z$-basis of $I$. The \emph{point} of $(I,\alpha)$ is
\[
x(\alpha)=\bigl([\sigma_1(\alpha)],\dots,[\sigma_m(\alpha)]\bigr)\in X_K:=\PP^{n-1}(\R)^{r_1}\times D_n^{\,r_2},
\qquad D_n=\PP^{n-1}(\C)\smallsetminus\PP^{n-1}(\R).
\]
\end{definition}
For a complex place, $[\sigma_p(\alpha)]\notin\PP^{n-1}(\R)$. Indeed, if $\sigma_p(\alpha)=\mu v$ with $v$ real, the ratios $\sigma_p(\alpha_i)/\sigma_p(\alpha_1)$ would be real, hence $\sigma_p(K)\subset\R$, which is absurd.

The group $\GL_n(\Z)$ acts on $X_K$ by left multiplication on each factor. If $A\in\GL_n(\Z)$ and $\alpha'=\alpha A^{\mathsf T}$, that is $\alpha'_i=\sum_jA_{ij}\alpha_j$, then $\sigma_p(\alpha')=A\,\sigma_p(\alpha)$.

\begin{proposition}\label{prop:invariance}
\begin{enumerate}[label=(\alph*)]
\item For $\lambda\in K^\times$, $x(\lambda\alpha)=x(\alpha)$.
\item The bases of $I$ are the $\alpha A^{\mathsf T}$, $A\in\GL_n(\Z)$, and $x(\alpha A^{\mathsf T})=A\cdot x(\alpha)$.
\end{enumerate}
Hence the orbit $\GL_n(\Z)\cdot x(\alpha)$ depends only on the class of $I$.
\end{proposition}
\begin{proof}
(a) $\sigma_p(\lambda\alpha)=\sigma_p(\lambda)\sigma_p(\alpha)$, and the scalar factor disappears projectively. (b) is immediate.
\end{proof}

\begin{theorem}\label{thm:orbits}
Let $I,J$ be fractional ideals with bases $\alpha,\beta$. The following are equivalent:
\begin{enumerate}[label=(\roman*)]
\item $[I]=[J]$ in $\Cl(K)$;
\item $x(\beta)\in\GL_n(\Z)\cdot x(\alpha)$;
\item there are a place $p$ and $A\in\GL_n(\Z)$ with $[\sigma_p(\beta)]=A\,[\sigma_p(\alpha)]$.
\end{enumerate}
\end{theorem}
\begin{proof}
(i)$\Rightarrow$(ii) follows from Proposition~\ref{prop:invariance}, and (ii)$\Rightarrow$(iii) is clear. For (iii)$\Rightarrow$(i), put $\alpha'=\alpha A^{\mathsf T}$, again a basis of $I$, so that $[\sigma_p(\beta)]=[\sigma_p(\alpha')]$. The coordinate ratios are then equal: $\sigma_p(\beta_i/\beta_1)=\sigma_p(\alpha'_i/\alpha'_1)$ for all $i$. Since $\sigma_p$ is injective, $\beta_i/\beta_1=\alpha'_i/\alpha'_1$, so $\beta=\lambda\alpha'$ with $\lambda=\beta_1/\alpha'_1$, and $J=\lambda I$.
\end{proof}

\begin{remark}
A single place is enough to separate classes. The fundamental domain, on the other hand, involves all places (\S\ref{sec:product}). For $n=2$ and $K$ imaginary, $X_K=D_2=\mathcal H\sqcup\overline{\mathcal H}$, and Theorem~\ref{thm:orbits} is Gauss's correspondence, $\GL_2(\Z)$ exchanging the two half-planes.
\end{remark}

\subsubsection{Affine coordinates and the equivalence equation}
The point $[\sigma_p(\alpha)]$ has affine coordinates $\sigma_p(\alpha_i/\alpha_1)$. We put
\[
z(\alpha)=\Bigl(\frac{\alpha_2}{\alpha_1},\dots,\frac{\alpha_n}{\alpha_1}\Bigr)\in K^{n-1}.
\]
This is \emph{the point of the ideal read inside $K$}: all its images $\sigma_p(z(\alpha))$ are the affine coordinates of the components of $x(\alpha)$. The proof of Theorem~\ref{thm:orbits} gives at once the following statement.

\begin{corollary}[Equivalence equation]\label{cor:equation}
The ideals $I$ and $J$, with bases $\alpha$ and $\beta$, are equivalent if and only if there is $A=(a_{ij})\in\GL_n(\Z)$ such that, with $z=z(\alpha)$, $z'=z(\beta)$, $z_0=z'_0=1$,
\[
z'_{j}=\frac{a_{j+1,1}+a_{j+1,2}z_1+\dots+a_{j+1,n}z_{n-1}}{a_{11}+a_{12}z_1+\dots+a_{1n}z_{n-1}},\qquad j=1,\dots,n-1 .
\]
\end{corollary}
For $n=2$ this is $z'=(a_{21}+a_{22}z)/(a_{11}+a_{12}z)$.

\begin{example}[Cyclic ideals of a pure cubic field]\label{ex:cyclic}
Let $K=\Q(\theta)$ with $\theta^3=m$ and $\OK=\Z[\theta]$. The ideals $I$ with $\OK/I\simeq\Z/N$ are exactly
\[
I_s=\Z N+\Z(\theta-s)+\Z(\theta^2-s\theta),\qquad s^3\equiv m\pmod N .
\]
With $c=(s^3-m)/N$ one gets $s^3-Nc=m$, the analogue of $b^2-4ac=D$. The point of $I_s$ is
\[
z(I_s)=\Bigl(\frac{\theta-s}{N},\ \frac{\theta^2-s\theta}{N}\Bigr),
\]
the analogue of $(b+\sqrt D)/2a$, and Corollary~\ref{cor:equation} reads
\[
\frac{\theta-s}{N}=\frac{a_{21}+a_{22}\frac{\theta-s'}{N'}+a_{23}\frac{\theta^2-s'\theta}{N'}}{a_{11}+a_{12}\frac{\theta-s'}{N'}+a_{13}\frac{\theta^2-s'\theta}{N'}},
\qquad
\frac{\theta^2-s\theta}{N}=\frac{a_{31}+a_{32}\frac{\theta-s'}{N'}+a_{33}\frac{\theta^2-s'\theta}{N'}}{a_{11}+a_{12}\frac{\theta-s'}{N'}+a_{13}\frac{\theta^2-s'\theta}{N'}}.
\]
For an arbitrary cubic order with Delone--Faddeev form $f=(a,b,c,d)$ and basis $(1,\omega,\theta)$, the cyclic ideals of norm $N$ are the $\Z N+\Z(\omega-s)+\Z(\theta-t)$, where $(s,t)$ modulo $N$ satisfies the three congruences
\[
st\equiv-ad,\qquad s^2\equiv-ac+bs-at,\qquad t^2\equiv-bd+ds-ct .
\]
\end{example}

\subsection{The product of projective spaces and its fundamental domain}\label{sec:product}

\subsubsection{The embedding matrix and the form $S$}
To a basis $\alpha$ of $I$ we attach the real matrix $g(\alpha)\in\GL_n(\R)$ whose columns are $\sigma_p(\alpha)$ for the real places, and $\Ree\sigma_p(\alpha)$, $\Imm\sigma_p(\alpha)$ for the complex places. For $w=(w_1,\dots,w_m)\in\R^m$ we put
\[
S_\alpha(w)=\sum_{p=1}^m e^{2w_p}\,P_p(\alpha),\qquad P_p(\alpha)=\Ree\bigl(\sigma_p(\alpha)\,\sigma_p(\alpha)^*\bigr).
\]
For a real place $P_p=\sigma_p(\alpha)\sigma_p(\alpha)^{\mathsf T}$, and for a complex place $P_p=\Ree\sigma_p\,\Ree\sigma_p^{\mathsf T}+\Imm\sigma_p\,\Imm\sigma_p^{\mathsf T}$. This is the Gram matrix of the quadratic form
\[
S_\alpha(w)[x]=\sum_p e^{2w_p}\Bigl|\sigma_p\Bigl(\sum_ix_i\alpha_i\Bigr)\Bigr|^2,
\]
that is, the trace form twisted by $w$. We have $S_\alpha(w)=g(\alpha)\,e^{2W}g(\alpha)^{\mathsf T}$, where $W$ is diagonal and repeats $w_p$ as many times as $d_p$. Finally $S_{\alpha A^{\mathsf T}}(w)=A\,S_\alpha(w)\,A^{\mathsf T}$.

\subsubsection{The torus of a class}
Let $\ell(\varepsilon)=(\log|\sigma_p(\varepsilon)|)_p$ be the logarithmic embedding of a unit. Then
\[
S_{\varepsilon\alpha}(w)=S_\alpha\bigl(w+\ell(\varepsilon)\bigr).
\]
Since $\varepsilon\alpha$ is again a basis of $I$, we have $\varepsilon\alpha=\alpha M_\varepsilon^{\mathsf T}$ with $M_\varepsilon\in\GL_n(\Z)$. The map $w\mapsto[S_\alpha(w)]\in\GL_n(\Z)\backslash\mathcal P_n$ is therefore periodic under the unit lattice $\Lambda_K=\ell(\OK^\times)$, which lies in the hyperplane $H=\{\sum_pd_pw_p=0\}$. By Dirichlet's unit theorem, it describes a \emph{compact torus} $H/\Lambda_K$ of dimension $m-1$.

In $\SL_n(\R)$ this torus is the orbit $g(\alpha)\,T$ of the torus
\[
T=\Bigl\{\prod_pt_p:\ t_p\in\R^\times\ \text{(real)},\ t_p\in\C^\times\ \text{(complex)},\ \prod|t_p|^{d_p}=1\Bigr\},
\]
of dimension $n-1$. The rotations $t_p/|t_p|$ of the complex places do not change $S$: the factor $(S^1)^{r_2}$ of the torus lies entirely in a fibre of the fundamental domain. It is only visible in the space of points.

\subsubsection{Realisation in $\PP^{n-1}(\C)^{n-1}$}
\begin{proposition}\label{prop:chain}
Let $n\ge3$ and $g\in\GL_n(\R)$, with columns $c_1,\dots,c_n$. Put
\[
\Phi(g)=\bigl([c_1+ic_2],\,[c_2+ic_3],\,\dots,\,[c_{n-1}+ic_n]\bigr)\in\PP^{n-1}(\C)^{n-1}.
\]
\begin{enumerate}[label=(\alph*)]
\item $\Phi$ is equivariant: $\Phi(hg)=h\cdot\Phi(g)$ for $h\in\GL_n(\R)$.
\item The stabiliser of $\Phi(1)$ in $\GL_n(\R)$ is $\R^\times\cdot1$. Hence $\Phi$ identifies $\SL_n(\R)$ (for $n$ odd) or $\SL_n(\R)/\{\pm1\}$ (for $n$ even) with an orbit, on which $\SL_n(\Z)$ acts freely and properly.
\item The orbit has dimension $n^2-1$ and codimension $(n-1)(n-3)$. It is open if and only if $n=3$.
\end{enumerate}
\end{proposition}
\begin{proof}
(a) is clear. (b) Suppose $g(e_j+ie_{j+1})=\lambda_j(e_j+ie_{j+1})$ for $1\le j\le n-1$, with $\lambda_j=a_j+ib_j$. Taking real and imaginary parts, $ge_{j+1}=b_je_j+a_je_{j+1}$, while equation $j+1$ gives $ge_{j+1}=a_{j+1}e_{j+1}-b_{j+1}e_{j+2}$. Hence $b_j=b_{j+1}=0$ and $a_j=a_{j+1}$: all $\lambda_j$ equal the same real number $a$, and $g=a\cdot1$. (c) $\dim_\R\PP^{n-1}(\C)^{n-1}=2(n-1)^2$ and $2(n-1)^2-(n^2-1)=(n-1)(n-3)$.
\end{proof}

\begin{proposition}[The form attached to the points]\label{prop:Sformula}
Let $p=(p_1,\dots,p_{n-1})$ lie in the orbit $\Phi(\GL_n(\R))$. There are representatives $v_j\in\C^n$ of $p_j$, unique up to a common real factor, such that
\[
\Imm v_{j-1}=\Ree v_j,\qquad 2\le j\le n-1 .
\]
They are found by solving a homogeneous real linear system whose kernel has dimension $1$. Then $g=(\Ree v_1\mid \Ree v_2\mid\dots\mid\Ree v_{n-1}\mid\Imm v_{n-1})$ satisfies $\Phi(g)=p$, and
\[
S(p):=g\,g^{\mathsf T}=\sum_{j=1}^{n-1}\Ree(v_jv_j^*)-\sum_{j=2}^{n-1}u_ju_j^{\mathsf T},\qquad u_j=\Ree v_j .
\]
\end{proposition}
\begin{proof}
$\Ree(v_jv_j^*)=c_jc_j^{\mathsf T}+c_{j+1}c_{j+1}^{\mathsf T}$. The sum counts the inner columns $c_2,\dots,c_{n-1}$ twice, and the second sum removes them once. Uniqueness follows from Proposition~\ref{prop:chain}(b).
\end{proof}

For $n=3$ this gives $S(p,q)=\Ree(vv^*)+\Ree(ww^*)-uu^{\mathsf T}$, where $u=\Imm v=\Ree w$.

\begin{remark}[Complex structure]
For $n=3$ the stabiliser is trivial (Proposition~\ref{prop:chain}), and $\SL_3(\Z)\backslash\SL_3(\R)$ inherits the structure of a complex manifold of dimension $4$. For $n$ even, no orbit is open in a product of copies of $\PP^{n-1}(\C)$, since $n^2-1$ is odd; a minimal frame then contains a real point.
\end{remark}

\subsubsection{The fundamental domain}
Let $\Mn\subset\mathcal P_n$ be Minkowski's domain for $\GL_n(\Z)$: the set of $S$ with $S[x]\ge s_{kk}$ for every $k$ and every $x\in\Z^n$ with $\gcd(x_k,\dots,x_n)=1$, and $s_{k,k+1}\ge0$ for $1\le k\le n-1$. Every $S\in\mathcal P_n$ is $\GL_n(\Z)$-equivalent to an element of $\Mn$, and two interior points of $\Mn$ are never equivalent~\cite{Minkowski,vdW}. For $n\le4$ it is enough to take $x\in\{0,\pm1\}^n$ (Minkowski; see~\cite{vdW}). For $n=3$ the domain is given by
\[
s_{11}\le s_{22}\le s_{33},\quad 0\le2s_{12}\le s_{11},\quad 2|s_{13}|\le s_{11},\quad 0\le 2s_{23}\le s_{22},
\]
together with $2(s_{12}+s_{23}-s_{13})\le s_{11}+s_{22}$ when $s_{13}<0$. After the sign normalisation $s_{12},s_{23}\ge0$, this is Minkowski's classical list for ternary forms (Seeber, Gauss, Minkowski).

\begin{definition}
The \emph{fundamental domain} in the product is
\[
\mathcal F_n=\bigl\{p\in\Phi(\GL_n(\R)) :\ S(p)\in\Mn\bigr\}.
\]
It is well defined, since $\Mn$ is stable under homotheties.
\end{definition}
Since $S(A\cdot p)=A\,S(p)\,A^{\mathsf T}$, the set $\mathcal F_n$ meets every $\GL_n(\Z)$-orbit, and no two of its interior points are equivalent. The point of an ideal at the instant $w$ of the torus is $\Phi(g(\alpha)e^W)$, and its form is $S_\alpha(w)$.

\subsection{The Hermite frame and the index form in degree $n$}\label{sec:frame}
Proposition~\ref{prop:flagsnminus1} says that the rational flags of $K$ modulo $K^\times$ are those of $K/\Q$. This section describes the geometry that $K$ puts on $K/\Q$; it is the structure behind the reduction of the previous sections, and it is what makes degree $n$ recursive.

\subsubsection{The frame}
Let $K_\C=K\otimes\C=\bigoplus_{i=1}^n\C e_i$ with $e_i$ the idempotents (one for each embedding $\sigma_i$), so that $1=\sum_ie_i$. Let $\bar e_i$ be the image of $e_i$ in $(K/\Q)\otimes\C=K_\C/\C\cdot1$.
\begin{proposition}\label{prop:frame}
\begin{enumerate}
\item The points $[\bar e_1],\dots,[\bar e_n]$ form a projective frame of $\PP((K/\Q)\otimes\C)\simeq\PP^{n-2}(\C)$: any $n-1$ of them are independent and $\sum_i\bar e_i=0$. The frame is stable under $\Gal(\bar\Q/\Q)$, with $r_1$ real points and $r_2$ pairs of complex conjugate points; it is the projection from $[1]$ of the $n$ eigenpoints of the torus $T_K$.
\item The index form of a basis $1,\omega_1,\dots,\omega_{n-1}$ of $\cO_K$,
\[I_K(x)=\frac{1}{\sqrt{d_K}}\prod_{i<j}\big(\sigma_i-\sigma_j\big)\Big(\sum_kx_k\omega_k\Big),\qquad |I_K(x)|=[\cO_K:\Z[\textstyle\sum x_k\omega_k]],\]
is a form of degree $n(n-1)/2$ in $n-1$ variables whose zero set in $\PP^{n-2}(\C)$ is the union of the $\binom n2$ hyperplanes $H_{ij}$ spanned by the frame points $\bar e_k$, $k\ne i,j$.
\item The lattice $\cO_K/\Z$ in the real space $(K/\Q)\otimes\R=K_\R/\R\cdot1$, together with the frame, defines a point
\[x_K\in\PGL_{n-1}(\Z)\backslash\PGL_{n-1}(\R)/W_{(r_1,r_2)},\]
where $W_{(r_1,r_2)}=S_{r_1}\times(S_{r_2}\ltimes(\Z/2)^{r_2})$ permutes the real places and the complex pairs and conjugates the latter. Changing the basis of $\cO_K$ does not change $x_K$.
\end{enumerate}
\end{proposition}
\begin{proof}
(1) $e_1,\dots,e_n$ is a basis of $K_\C$, so the images of any $n-1$ of them span the quotient by $\C\cdot1$, and $\sum\bar e_i=\overline1=0$. Galois permutes the embeddings, hence the idempotents, compatibly with complex conjugation. The $e_i$ span the eigenlines of multiplication by $K$.
(2) $\sigma_i-\sigma_j$ is a linear form on $K_\C$ vanishing on $1$ and on $e_k$ for $k\ne i,j$; these $n-1$ vectors span a hyperplane of $K_\C$ containing $1$, whose image is the hyperplane of $\PP^{n-2}$ spanned by the $\bar e_k$, $k\ne i,j$. The index formula is $\disc(\gamma)=[\cO_K:\Z[\gamma]]^2d_K$.
(3) A projective frame with the relation $\sum\bar e_i=0$ determines the vectors $\bar e_i$ up to one common scalar. Over $\R$ the real points and the real and imaginary parts of the complex pairs give a basis of $K_\R/\R1$ determined up to a scalar and to $W_{(r_1,r_2)}$; expressing a $\Z$-basis of $\cO_K/\Z$ in it gives an element of $\GL_{n-1}(\R)$, well defined up to $\GL_{n-1}(\Z)$ on the left and to scalars and $W_{(r_1,r_2)}$ on the right.
\end{proof}

\subsubsection{Degrees $2$, $3$, $4$}
\begin{example}[$n=2$]
$\PP^0$ is a point, the frame is $\{\bar e_1=-\bar e_2\}$, the index form is the linear form $x\mapsto\pm x$, and $x_K$ is trivial. All the information is in the norm form $ax^2+bxy+cy^2$, which is Gauss's case.
\end{example}
\begin{example}[$n=3$]
The frame is three points of $\PP^1$: for $K$ complex cubic, a real point $t_0$ and a conjugate pair $z_K,\bar z_K$; for $K$ totally real, three real points. The index form is a binary cubic form, the Delone--Faddeev form of $\cO_K$, with roots $t_0,z_K,\bar z_K$. The point $x_K$ is the pair $(z_K,\text{direction from }z_K\text{ to }t_0)$, a point of the unit tangent bundle $\PGL_2(\Z)\backslash\PGL_2(\R)$ of the modular curve. For $K=\Q(\theta)$, $\theta^3=\theta^2-1$ ($d_K=-23$), with basis $1,\theta,\theta^2$ and $\gamma=x\theta+y\theta^2$: $I_K(x,y)=\pm(x^3-x^2y+y^3)$, $t_0=-0.75488\ldots$, $z_K=0.87744\ldots+0.74486\ldots i$, which reduces to $0.2151\ldots+1.3071\ldots i$ (checked with PARI/GP).
\end{example}
\begin{proposition}[$n=4$: the index form is the resolvent cubic on the pencil of the frame]\label{prop:quartic}
Let $n=4$. The conics of $\PP^2$ through the four frame points form a pencil $\{\lambda U+\mu V\}$ defined over $\Q$, with $U,V$ ternary quadratic forms. Its three degenerate members are the pairs of opposite sides $H_{ij}\cup H_{kl}$, $\{i,j,k,l\}=\{1,2,3,4\}$, and
\[I_K=c\cdot F(U,V),\qquad F(\lambda,\mu)=\det(\lambda A_U+\mu A_V),\]
for a constant $c$, where $A_U,A_V$ are the matrices of $U,V$. The roots of the binary cubic $F$ are the three pairings $\{\{i,j\},\{k,l\}\}$ of the embeddings, so $F$ defines the cubic resolvent algebra of $K$.
\end{proposition}
\begin{proof}
Conics through four points in general position form a pencil, defined over $\Q$ because the frame is Galois-stable. A member is degenerate iff its determinant vanishes, which happens at the three roots of $F$, and the degenerate members through four points in general position are the three pairs of lines joining them in pairs; the line through $\bar e_k,\bar e_l$ is $H_{ij}$, so the pairs are $H_{ij}\cup H_{kl}$, with equation $(\sigma_i-\sigma_j)(\sigma_k-\sigma_l)$ up to scalars. Hence $\prod_{i<j}(\sigma_i-\sigma_j)$ is, up to a scalar, the product of the three degenerate members. If $F(\lambda,\mu)=c_0\prod_r(\mu_r\lambda-\lambda_r\mu)$, the degenerate member at the root $(\lambda_r:\mu_r)$ is proportional to $\lambda_rU+\mu_rV$, and $\prod_r(\lambda_rU+\mu_rV)$ is proportional to $F(U,-V)$ up to the sign convention, i.e.\ to $F(U,V)$ after replacing $V$ by $-V$. Galois acts on the roots of $F$ as on the pairings, which is the definition of the cubic resolvent.
\end{proof}
So the index form in degree $4$ is a binary cubic form, a degree-$3$ index form, evaluated on a pencil: the recursion $4\to3\to2$ is visible on the forms themselves. (Over $\Z$ the pair $(U,V)$ is the pair of ternary quadratic forms of Bhargava's parametrisation of quartic rings, and $F$ is its cubic resolvent form; the frame gives the geometric reason.)
\begin{example}[$n=4$]
For the totally complex quartic field of discriminant $117$, $K=\Q[x]/(x^4-x^3-x^2+x+1)$, the frame consists of two pairs of conjugate points of $\PP^2(\C)$; $x_K$ is a point of $\PGL_3(\Z)\backslash\PGL_3(\R)/W_{(0,2)}$; the closed orbit of $K$ in $\SL_4(\Z)\backslash\SL_4(\R)$ is a $3$-torus, and its fundamental unit $\varepsilon$ has $\Z[\varepsilon]=\cO_K$.
\end{example}

\begin{remark}[flats and CM points]
The torus $T_K(\R)^1$ of a field of degree $n$ has a closed flat in $\SL_n(\Z)\backslash\SL_n(\R)/\SO(n)$, a compact torus of dimension $r_1+r_2-1$; the reduction of this paper is the reduction of the points of this flat. When $r_2=\lfloor n/2\rfloor$, and only then, the torus fixes a point of the flag domain $D_n$ (a CM point) and the compact cycles $\SO(n)/T$ of the points of the flat all pass through it: the flat is \emph{concurrent}.
\end{remark}

\section{Reduction theory}\label{sec:reduction}
\subsection{Reduced points and the class number}\label{sec:reduced}

\begin{definition}
A basis $\beta$ of a fractional ideal $J$ is \emph{reduced} if there is $w\in\R^m$ with $S_\beta(w)\in\Mn$. The corresponding \emph{reduced point} is $z(\beta)\in K^{n-1}$. We write
\[
\Red(J)=\{z(\beta):\ \beta\text{ a reduced basis of }J\}\subset K^{n-1}.
\]
\end{definition}
In other words, $z(\beta)$ is reduced when the torus of the class crosses the fundamental domain $\mathcal F_n$ at the point $\Phi(g(\beta)e^W)$.

\begin{proposition}[Linear criterion]\label{prop:linear}
Let $L$ range over the linear forms $S\mapsto S[x]-s_{kk}$ and $S\mapsto s_{k,k+1}$ that define $\Mn$. A basis $\beta$ is reduced if and only if the linear system
\[
\sum_{p=1}^m x_p\,L\bigl(P_p(\beta)\bigr)\ \ge\ 0\quad\text{for all }L,\qquad x\in\R_{>0}^m,
\]
has a solution.
\end{proposition}
\begin{proof}
$S_\beta(w)=\sum_pe^{2w_p}P_p(\beta)$. Put $x_p=e^{2w_p}$; the conditions are linear in $x$.
\end{proof}

For an imaginary quadratic field $m=1$, and the criterion becomes $S_\beta\in\mathcal M_2$. If $S_\beta[x]=a x^2+b xy+c y^2$, this reads $0\le b\le a\le c$: Gauss's condition, up to the sign of $b$ (see Example~\ref{ex:gauss}).

\begin{theorem}\label{thm:reduced}
Let $I$ be a fractional ideal of $K$.
\begin{enumerate}[label=(\roman*)]
\item $\Red(I)$ is finite and non-empty.
\item $\Red(\lambda I)=\Red(I)$ for $\lambda\in K^\times$.
\item For every $z\in K^{n-1}$ of the form $z(\beta)$, with $\beta$ a basis of an ideal $J$, the lattice $\Z+\Z z_1+\dots+\Z z_{n-1}$ is the ideal $\beta_1^{-1}J$, which lies in the class of $J$.
\item If $\Red(I)\cap\Red(J)\neq\emptyset$, then $[I]=[J]$ and $\Red(I)=\Red(J)$.
\end{enumerate}
\end{theorem}
\begin{proof}
(iii) $(1,z_1,\dots,z_{n-1})=\beta_1^{-1}\beta$ is a basis of $\beta_1^{-1}J$. (iv) follows from (iii) and (ii). (ii): the bases of $\lambda I$ are the $\lambda\beta$, $S_{\lambda\beta}(w)=S_\beta(w+\ell(\lambda))$ and $z(\lambda\beta)=z(\beta)$.

(i) \emph{Non-empty.} $S_\alpha(0)$ is $\GL_n(\Z)$-equivalent to an element of $\Mn$, which gives a reduced basis.

\emph{Finite.} Let $C\subset H$ be a compact fundamental domain for $\Lambda_K$. If $\beta$ is reduced at $w$, write $w=w_0+\ell(\varepsilon)+t(1,\dots,1)$ with $w_0\in C$; then $\varepsilon\beta$ is reduced at $w_0$, because $\Mn$ is stable under homotheties, and $z(\varepsilon\beta)=z(\beta)$. It is therefore enough to count bases reduced at some point of $C$. The set $\{S_\alpha(w):w\in C\}$ is compact in $\mathcal P_n$, and the Siegel finiteness property of Minkowski's domain~\cite{Minkowski,vdW} shows that only finitely many $A\in\GL_n(\Z)$ satisfy $A S_\alpha(w)A^{\mathsf T}\in\Mn$ for some $w\in C$.
\end{proof}

\begin{theorem}[Class number formula]\label{thm:main}
For every number field $K$,
\[
h_K=\#\bigl\{\Red(I)\;:\;I\subseteq\OK\ \text{an integral ideal},\ N(I)\le M_K\bigr\}.
\]
Equivalently, $h_K$ is the number of classes of the equivalence relation generated by ``belonging to the same $\Red(I)$'' on the union $\bigcup_{N(I)\le M_K}\Red(I)\subset K^{n-1}$.
\end{theorem}
\begin{proof}
Every class contains an integral ideal of norm at most $M_K$. We conclude by Theorem~\ref{thm:reduced}.
\end{proof}

\begin{remark}[Unconditional bound]\label{rem:bound}
In a computation one only obtains a subset $R(I)\subseteq\Red(I)$. We put two ideals in the same group as soon as their sets $R$ share a point, which is an exact equality in $K^{n-1}$. By Theorem~\ref{thm:reduced}(iii), this never merges two distinct classes, and each class gives at least one group. The number $h_*$ of groups obtained therefore always satisfies $h_*\ge h_K$, without any hypothesis. Equality $h_*=h_K$ holds as soon as the computed sets are complete. In rank $1$, completeness is witnessed by the closing of the cycle (\S\ref{sec:cycles}).
\end{remark}

\subsection{Cycles, cell exits and units}\label{sec:cycles}

\subsubsection{Rank $1$: walking along the torus}
Assume $m=2$, i.e.\ $K$ is real quadratic, complex cubic or totally complex quartic. We parametrise the hyperplane $H$ by $w(\tau)=\tau\,(d_2,-d_1)$, so that
\[
S_\beta(\tau)=e^{2d_2\tau}P_1(\beta)+e^{-2d_1\tau}P_2(\beta).
\]

\begin{proposition}[Cells and closed-form exits]\label{prop:exit}
For every basis $\beta$ and every linear form $L$ defining $\Mn$, the function $f_L(\tau)=L(S_\beta(\tau))=a_Le^{2d_2\tau}+b_Le^{-2d_1\tau}$, where $a_L=L(P_1(\beta))$ and $b_L=L(P_2(\beta))$, changes sign at most once. More precisely, if $a_L<0<b_L$, it becomes negative after
\[
\tau_L=\frac{1}{2n}\,\log\Bigl(-\frac{b_L}{a_L}\Bigr),
\]
since $d_1+d_2=n$. Consequently, the set of $\tau$ at which $\beta$ is reduced is an interval, the \emph{cell} of $\beta$, and its right end is $\min\{\tau_L: a_L<0<b_L\}$.
\end{proposition}
\begin{proof}
$f_L(\tau)e^{2d_1\tau}=a_Le^{2n\tau}+b_L$ is monotone in $\tau$, and an intersection of intervals is an interval.
\end{proof}
For a complex cubic field, with $\rho=e^{-\tau}$ and the real place first, this is the condition $\rho^6=-a_L/b_L$.

\begin{algorithm}[Gauss reduction in rank $1$]\label{alg:rank1}
Input: a basis $\alpha$ of an ideal $I$.
\begin{enumerate}[label=(\arabic*)]
\item Choose $\tau_0$ and a reduced basis $\beta^{(0)}$ of $I$ at $\tau_0$; put $z^{(0)}=z(\beta^{(0)})$.
\item Compute the right end $\tau^+$ of the cell of $\beta^{(k)}$ by Proposition~\ref{prop:exit}. Reduce $S_\alpha(\tau^++\delta)$, that is, find $B\in\GL_n(\Z)$ with $B\,S_\alpha(\tau^++\delta)\,B^{\mathsf T}\in\Mn$; this gives the next basis $\beta^{(k+1)}=\alpha B^{\mathsf T}$ and the point $z^{(k+1)}$.
\item Stop at the first $k$ such that $z^{(k)}=z^{(j)}$ for some $j<k$, an exact equality in $K^{n-1}$, with $\beta^{(k)}_1/\beta^{(j)}_1$ not a root of unity.
\end{enumerate}
Output: the cycle $(z^{(j)},\dots,z^{(k-1)})$, which is the set $\Red(I)$, and the unit $\varepsilon=\beta^{(k)}_1/\beta^{(j)}_1$.

In practice, to guard against rounding errors near the walls, we also locate the walls by bisection between two sampling points. Since every cell is an interval (Proposition~\ref{prop:exit}), no cell longer than the bisection precision can be missed.
\end{algorithm}

\begin{theorem}[The cycle gives the fundamental unit]\label{thm:unit}
In Algorithm~\ref{alg:rank1}, $\varepsilon$ is a fundamental unit of $\OK$, up to a root of unity. The regulator is $R_K=d_1d_2\,|t_\varepsilon|$, where $t_\varepsilon$ is the translation that maps the cell of $\beta^{(j)}$ onto that of $\beta^{(k)}$, that is, the length of the period in $\tau$.
\end{theorem}
\begin{proof}
If $z(\beta^{(k)})=z(\beta^{(j)})$, then $\beta^{(k)}=\lambda\beta^{(j)}$ with $\lambda I=I$, so $\lambda\in\OK^\times$. The cell of $\lambda\beta^{(j)}$ is the translate of the cell of $\beta^{(j)}$ by the component of $\ell(\lambda)$ along $H$, which is $\tau$ with $\log|\sigma_1\lambda|=d_2\tau$. Conversely, every unit $\eta$ brings back the initial cell, translated by $\ell(\eta)$. The first return thus corresponds to the smallest positive translation, that is, to a generator of $\OK^\times$ modulo torsion. Then $R_K=d_1|\log|\sigma_1\varepsilon||=d_1d_2|t_\varepsilon|$.
\end{proof}

\begin{remark}[Symmetries]
If the lattice has automorphisms, several reduced bases have the same form $S$. We then take as the point of the cell the smallest of the corresponding points $z(\beta)$, for a fixed total order on $K^{n-1}$. The whole torus may be covered by a single cell, for instance for $\Q(\zeta_5)$; the return is then detected by $\beta_1$ changing by a non-trivial unit inside the cell.
\end{remark}

\begin{remark}
For $n=2$ real, this is Lagrange's algorithm: the period of the reduced points gives the fundamental unit. For $n=3$ it is a version of Voronoi's algorithm~\cite{Voronoi,DelFad}, formulated in Minkowski's domain for $\GL_3(\Z)$. Equality of two reduced points is an \emph{exact} equality of elements of $K$, tested in rational arithmetic in a basis of $\OK$.
\end{remark}

\subsubsection{Rank $\ge2$}
The torus $H/\Lambda_K$ now has dimension $m-1\ge2$, and $\Red(I)$ is the set of reduced points of the cells of this torus. Units still appear through repetitions: if $z(\beta)=z(\beta')$ for two bases reduced at $w$ and $w'$, then $\beta'=\lambda\beta$ with $\lambda\in\OK^\times$. We proceed as follows.
\begin{enumerate}[label=(\arabic*)]
\item Draw points $w$ in discs of increasing radius and collect the reduced points. Each repetition gives a unit $\lambda=\beta'_1/\beta_1$, exactly.
\item As soon as two independent units are found, run over a grid of the parallelogram they span. They generate a subgroup of finite index, which is enough to cover the torus.
\end{enumerate}
No unit is given as input. For a field of signature $(r_1,r_2)$, the regulator is read off the covolume $V$ of the lattice found in $H$:
\[
R=V\,\prod_pd_p\Big/\Bigl(\sum_pd_p^2\Bigr)^{1/2}.
\]
The ratio $R/R_K$ is the index of the subgroup found, a positive integer.

\subsection{Direct enumeration \`a la Gauss}\label{sec:direct}

Gauss does not start from the ideals of a given class: he bounds the coefficients of a reduced form, $a\le\sqrt{|D|/3}$ and $|b|\le a$, and enumerates all reduced forms of discriminant $D$ at once. The class number is then read off as the number of reduced forms, or, for $D>0$, as the number of cycles. Buchmann proved the analogous finiteness for his reduced ideals, with $L(B)\le\sqrt D$ and $N(B)\le D^{(n-1)/2}$, and observed that the class number is the number of their cycles \cite[Th.~6.3]{Buchmann87}. We now do the same for our reduced points, with a sharper bound coming from Hermite's constant.

\subsubsection{The Hermite--Gauss bound}
For a reduced point $z\in K^{n-1}$ write $\Lambda_z=\Z+\Z z_1+\dots+\Z z_{n-1}$, which is a fractional ideal (Theorem~\ref{thm:reduced}(iii)). Let $\gamma_n$ be Hermite's constant: $\gamma_2^2=4/3$, $\gamma_3^3=2$, $\gamma_4^4=4$, $\gamma_5^5=8$, $\gamma_6^6=64/3$.

\begin{theorem}[Hermite--Gauss bound]\label{thm:hermite}
Let $z$ be a reduced point of $K$. Then $\OK\subseteq\Lambda_z$, so that $\mathfrak a_z:=\Lambda_z^{-1}$ is an integral ideal, and
\[
N(\mathfrak a_z)\ \le\ B_K:=\Bigl(\frac{\gamma_n}{n}\Bigr)^{n/2}\sqrt{|\Delta_K|}.
\]
Moreover, if $(1,z_1,\dots,z_{n-1})$ is reduced at $w$, normalised by $\sum_pd_pw_p=0$, then
\[
\sum_pd_pe^{2w_p}\ \le\ \gamma_n\Bigl(\frac{|\Delta_K|}{N(\mathfrak a_z)^2}\Bigr)^{1/n}.
\]
For $n=2$ the bound reads $N(\mathfrak a_z)\le\sqrt{|D|/3}$, which is Gauss's bound $a\le\sqrt{|D|/3}$ for reduced forms.
\end{theorem}
\begin{proof}
$\Lambda_z$ is an $\OK$-module containing $1$, so it contains $\OK$, and $\Lambda_z^{-1}\subseteq\OK$. Replacing $S$ by the trace form
\[
T_w[x]=\sum_pd_pe^{2w_p}|\sigma_p(x)|^2=\sum_{\sigma}e^{2w_{p(\sigma)}}|\sigma(x)|^2
\]
only shifts $w$ at the complex places by $\tfrac12\log2$, so the same basis $(1,z)$ is Minkowski reduced for $T_w$ at some $w$, which we normalise by $\sum_pd_pw_p=0$ using homogeneity. Then $1$ is a shortest non-zero vector of $\Lambda_z$ for $T_w$, and by Hermite's inequality $T_w[1]\le\gamma_n(\det T_w)^{1/n}$. Here $\det T_w=|\det(\sigma(\beta_i))|^2=N(\Lambda_z)^2|\Delta_K|$, since $\sum_pd_pw_p=0$. On the other hand, by the weighted arithmetic--geometric mean inequality,
\[
T_w[1]=\sum_pd_pe^{2w_p}\ \ge\ n\prod_pe^{2w_pd_p/n}=n .
\]
Hence $n\le\gamma_n(N(\Lambda_z)^2|\Delta_K|)^{1/n}$, that is $N(\Lambda_z)^{-1}\le(\gamma_n/n)^{n/2}|\Delta_K|^{1/2}$. For $n=2$, $\gamma_2/2=1/\sqrt3$.
\end{proof}

Since every class contains reduced points, every ideal class contains an integral ideal of norm at most $B_K$. This bound is of the same nature as the classical bounds obtained from Hermite's constant; we do not claim the corollary as new. For the modules $\Lambda_z$ it improves the bound $(2/\pi)^{r_2}\sqrt{|\Delta_K|}$ that Buchmann's Proposition~2.2 gives for all modules having $1$ as a minimum. Table~\ref{tab:bounds} compares it with the Minkowski bound: it is better for totally complex fields of degree $4$ and $6$, and for quintic fields of signature $(1,2)$.

\begin{table}[ht]
\centering\small
\begin{tabular}{lccccccc}
\toprule
$n$ & $2$ & $3$ & $4$ & $4$ & $5$ & $5$ & $6$\\
signature & any & any & $(4,0)$ & $(0,2)$ & $(5,0)$ & $(1,2)$ & $(0,3)$\\
\midrule
$(\gamma_n/n)^{n/2}$ & $0.577$ & $0.272$ & $0.125$ & $0.125$ & $0.0506$ & $0.0506$ & $0.0214$\\
$(4/\pi)^{r_2}n!/n^n$ & $0.5$, $0.637$ & $0.222$, $0.283$ & $0.0938$ & $0.152$ & $0.0384$ & $0.0622$ & $0.0319$\\
\bottomrule
\end{tabular}
\caption{The constant of $B_K$ compared with the Minkowski constant, for which the value depends on the signature ($n=2$: real, imaginary; $n=3$: totally real, complex).}\label{tab:bounds}
\end{table}

\subsubsection{The set of all reduced points}
For an integral ideal $\mathfrak a$, let $\Red_1(\mathfrak a)$ be the set of reduced points $z$ with $\Lambda_z=\mathfrak a^{-1}$, that is, of reduced bases of $\mathfrak a^{-1}$ whose first vector is a unit. Let $\mathcal R_K$ be the set of all reduced points of $K$.

\begin{theorem}[Direct description]\label{thm:direct}
\begin{enumerate}[label=(\roman*)]
\item $\mathcal R_K=\bigsqcup_{\mathfrak a\subseteq\OK,\ N(\mathfrak a)\le B_K}\Red_1(\mathfrak a)$, a finite disjoint union.
\item Each $\Red_1(\mathfrak a)$ is obtained by scanning the explicit compact window of Theorem~\ref{thm:hermite}, in which $1$ can be the first vector of a reduced basis of $\mathfrak a^{-1}$.
\item Join two reduced points by an edge when their cells are adjacent on the torus of a class. The connected components of the resulting graph on $\mathcal R_K$ are exactly the sets $\Red(I)$. Hence
\[
h_K=\#\{\text{connected components of }\mathcal R_K\}.
\]
\item For an imaginary quadratic field the graph has no edges, $\mathcal R_K$ is the set of reduced forms of Gauss, and $h_K=\#\mathcal R_K$. For a real quadratic field, or more generally in rank $1$, the components are cycles.
\end{enumerate}
\end{theorem}
\begin{proof}
(i) Every reduced point lies in $\Red_1(\Lambda_z^{-1})$, and $N(\Lambda_z^{-1})\le B_K$ by Theorem~\ref{thm:hermite}. The union is disjoint because $z$ determines $\Lambda_z$. (ii) is the second part of Theorem~\ref{thm:hermite}. (iii) The cells of the torus of a class cover a connected space, so their adjacency graph is connected; edges only join cells of the same torus, hence of the same class (Theorem~\ref{thm:reduced}). (iv) In rank $0$ the torus is a point; in rank $1$ it is a circle.
\end{proof}

The resulting algorithm uses only the discriminant, a $\Z$-basis of $\OK$ and its multiplication table.
\begin{algorithm}[Direct Gauss reduction]\label{alg:direct}
\begin{enumerate}[label=(\arabic*)]
\item Enumerate the integral ideals $\mathfrak a$ with $N(\mathfrak a)\le B_K$, by the congruence conditions of Example~\ref{ex:cyclic} and their analogues for non-cyclic ideals. This is Gauss's step ``$a\le\sqrt{|D|/3}$, $b^2\equiv D\pmod{4a}$''.
\item For each $\mathfrak a$, scan the window of Theorem~\ref{thm:hermite} and record the cells of $\mathfrak a^{-1}$, their reduced points, and the adjacencies between consecutive cells. In rank $1$ this is a walk along an explicit interval of $\tau$, with the exits of Proposition~\ref{prop:exit}; in rank $2$ it is a grid over an explicit compact region of the plane $H$.
\item Count the connected components.
\end{enumerate}
\end{algorithm}
No ideal class computation and no unit is used. In rank $1$ the walk crosses the end of the window by one cell, and the reduced point found there belongs to $\mathcal R_K$ by Theorem~\ref{thm:direct}(i); this provides the edges between the windows of different ideals.

\begin{example}
For $\Q(\sqrt{-23})$, $B_K=\sqrt{23/3}\approx2.77$: the three ideals of norm at most $2$ give $\#\mathcal R_K=3=h$, the three reduced forms of Gauss. For $\Q(\sqrt{79})$, $B_K\approx10.26$: $17$ ideals give $114$ reduced points in three cycles, of lengths $54$, $30$ and $30$. For $\Q(\sqrt[3]{11})$, $B_K\approx15.56$: $15$ ideals give $76$ reduced points in two cycles of length $38$.
\end{example}

\subsection{Counting reduced points}\label{sec:counting}

Let $T(K)=\#\mathcal R_K=\sum_{[I]}\#\Red(I)$ be the total number of reduced points. By Theorem~\ref{thm:direct},
\[
T(K)=\sum_{\mathfrak a\subseteq\OK,\ N(\mathfrak a)\le B_K}\#\Red_1(\mathfrak a),
\]
the analogue of the number of reduced forms of discriminant $D$. In rank $1$, Theorem~\ref{thm:unit} shows that the cells of a class cover a period of length $R_K/(d_1d_2)$ in $\tau$, so that
\[
\frac{\#\Red(I)}{R_K}=\frac{1}{d_1d_2}\cdot\bigl(\text{number of cells per unit of }\tau\text{ along the torus of }I\bigr).
\]
The question is how this rate behaves. The answer differs sharply between $n=2$ and $n=3$.

\subsubsection{$n=2$: an exact formula through continued fractions}
For a real quadratic field and an ideal class, let $a_1,\dots,a_\ell$ be the primitive period of the regular continued fraction of a reduced quadratic irrational of the class (of odd length when the class contains its own conjugate by a unit of norm $-1$), and $L$ the number of reduced points of the class. Let $e_2$ (resp. $e_3$) be the number of points of the closed geodesic of the class, in $\PGL_2(\Z)\backslash\mathbb H$, that are images of $i$ (resp. of $\rho=e^{i\pi/3}$), counted with multiplicity of passage.

\begin{theorem}\label{thm:cf}
\[
L=2\sum_{k=1}^{\ell}a_k+\ell-e_2-2e_3,\qquad\text{and}\qquad 0\le\ell-e_2-2e_3\le\ell .
\]
In particular $2\sum a_k\le L\le2\sum a_k+\ell$. Moreover $e_3>0$ only if some form $(A,-2(A+C),C)$ lies in the class, which forces $D=4(A^2+AC+C^2)$, and $e_2>0$ only if some form $(A,B,-A)$ lies in the class, which forces $D=B^2+4A^2$.
\end{theorem}

\begin{proof}
\emph{Cells.} For $n=2$, $S_\alpha(w)$ is the binary form whose root lies on the geodesic joining $\sigma_1(\alpha_2/\alpha_1)$ and $\sigma_2(\alpha_2/\alpha_1)$, and the torus of the class is the closed geodesic. Minkowski's domain for $\GL_2(\Z)$ is $\{a\le c,\ 0\le b\le a\}$ for $ax^2+2bxy+cy^2$, i.e.\ the triangle $F$ with vertices $i,\rho,\infty$, a fundamental domain for $\PGL_2(\Z)$. Its translates are the triangles of the barycentric subdivision of the Farey tessellation: each ideal Farey triangle $\Delta$ with vertices $v,a,b$ and centre $c$ (an image of $\rho$) is cut into six cells by the three geodesics joining a vertex to the midpoint of the opposite edge (images of $i$); these three geodesics meet at $c$. Hence $L$ is the number of cells crossed by the geodesic in one period. All the walls have rational endpoints, the geodesic has irrational endpoints, so it never runs along a wall.

\emph{Farey triangles.} By Series~\cite{Series}, in one period the geodesic crosses $\sum a_k$ Farey triangles; it enters each through an edge $va$ and leaves through an edge $vb$ having a common vertex $v$ (the pivot), and the pivot stays the same along a block of $a_k$ consecutive triangles and changes $\ell$ times per period.

\emph{Inside one Farey triangle.} The geodesic crosses each of the three lines through $c$ at most once. The line $v c$ separates $va$ from $vb$, so it is crossed exactly once; the line $a c$ is crossed iff the exit point lies in the half of $vb$ near $b$; the line $b c$ is crossed iff the entry point lies in the half of $va$ near $a$. If the geodesic does not pass through $c$, the number of cells crossed in $\Delta$ is therefore $2+f_{\rm in}+f_{\rm out}$, where $f=1$ when the crossing point lies in the half-edge far from the pivot. If it passes through $c$ it goes from a sector to the opposite one; the only opposite pair with one sector on $va$ and the other on $vb$ consists of the two far sectors, so it crosses $2$ cells instead of $4$.

\emph{Half-edge lemma.} If the geodesic crosses three consecutive edges $v a_0$, $v a_1$, $v a_2$ with the same pivot, the crossing with $va_1$ lies strictly in the half near $v$. Map $v$ to $\infty$ and the edges to $\Re z=k-1,k,k+1$. The geodesic is a half-circle of centre $x_0$ and radius $r$ with $x_0-r<k-1$ and $x_0+r>k+1$ (strict, since the endpoints are irrational), so $r>1$, $|k-x_0|<r-1$ and its height above $k$ is $\sqrt{r^2-(k-x_0)^2}>\sqrt{2r-1}>1$: it is above $k+i$, the midpoint of the edge.

\emph{Switch edges.} At an edge where the pivot changes, the two pivots are the two endpoints of the edge, so exactly one of the two indicators $f$ attached to that edge (one for each adjacent triangle) equals $1$. If the geodesic passes exactly through the midpoint $m$ of the edge, it goes from a cell to the opposite cell around $m$; normalising $m=i$, the edge to $\Re z=0$ and the pivots to $\infty$ then $0$, the geodesic has endpoints $-p<-1$ and $q=1/p<1$, so it descends through $i$: it leaves the left triangle in the half near $\infty$ and enters the right one in the half near $0$, both near halves. The edge then contributes $0$ instead of $1$. Interior edges of a block never pass through their midpoint, by the half-edge lemma.

\emph{Summing.} Over one period, $\sum_\Delta 2=2\sum a_k$; interior edges contribute $0$; each of the $\ell$ switch edges contributes $1$, minus $1$ for each passage through the midpoint of an edge, and minus $2$ for each passage through a centre (which uses the two far indicators of a single triangle, both carried by switch edges). This is the formula, and the deficit $e_2+2e_3$ is at most the number $\ell$ of switch edges. Finally, the geodesic of the form $Ax^2+Bxy+Cy^2$ is $A|z|^2+B\Re z+C=0$; it contains $\rho$ iff $B=-2(A+C)$, and $i$ iff $C=-A$.
\end{proof}

\begin{corollary}\label{cor:unbounded}
For $d=m^2+1$ square-free, the principal class of $\Q(\sqrt d)$ has at least $4m$ reduced points while $R=\log(m+\sqrt{m^2+1})$; hence $T/(hR)$ is unbounded on real quadratic fields.
\end{corollary}
\begin{proof}
$\sqrt{m^2+1}=[m;\overline{2m}]$, so the primitive period is $(2m)$ and Theorem~\ref{thm:cf} gives $L\ge2\cdot2m$; the fundamental unit is $m+\sqrt{m^2+1}$.
\end{proof}

\subsection{One reduced point per class: summits}\label{sec:summit}

In Gauss's definite case each class has exactly one reduced point. As soon as the unit group is infinite this cannot hold for the points $x_I$ themselves: for every unit $\varepsilon$, the matrix $M_\varepsilon\in\GL_n(\Z)$ defined by $\varepsilon\alpha=M_\varepsilon\alpha$ satisfies $M_\varepsilon\cdot x_I=x_I$, so $x_I$ has an infinite stabiliser and no fundamental domain can select it once. We first record that duplicating the point does not help, and then show how to recover one reduced point per class.

\subsubsection{Diagonal points}
For $p=[v+iw]\in\PP^2(\C)\smallsetminus\PP^2(\R)$, let $\Pi(p)=\R v+\R w\subset\R^3$; this real plane does not depend on the representative.

\begin{proposition}\label{prop:diagonal}
Let $\Omega=\{(p,q)\in D_3\times D_3:\ \Pi(p)\ne\Pi(q)\}$ and $\Delta=\{(p,p)\}$. Then $\Phi(\SL_3(\R))\subset\Omega$, the sets $\Omega$ and $\Delta$ are disjoint and $\GL_3(\Z)$-invariant, and consequently no point $(x_I,x_I)$ is $\GL_3(\Z)$-equivalent to a point of the fundamental domain $\mathcal F_3$.
\end{proposition}
\begin{proof}
For $g=(c_1,c_2,c_3)$, $\Pi([c_1+ic_2])=\R c_1+\R c_2$ and $\Pi([c_2+ic_3])=\R c_2+\R c_3$, which are distinct since $\det g\ne0$. The action $p\mapsto\gamma p$ maps $\Pi(p)$ to $\gamma\Pi(p)$, so both sets are invariant, and they are disjoint by definition.
\end{proof}
\begin{remark}
$\overline{\mathcal F_3}$ is not at positive distance from $\Delta$: for $g=\mathrm{diag}(\epsilon,1,\epsilon^{-1})k$ with $k$ orthogonal, the form $S=gg^{\mathsf T}$ is reduced, and as $\epsilon\to0$ both planes tend to $\R e_2+\R e_3$. The obstruction is the invariance, not a distance.
\end{remark}
For a complex cubic field the second plane must therefore come from the real place, $\R^3=\R\sigma_1(\alpha)\oplus\Pi(x_I)$, and its scale relative to the complex place is the free parameter of the torus.

\subsubsection{Summits}
Let $K$ have unit rank $1$, let $I$ be an ideal with basis $\alpha$, and let $S(t)=S_\alpha(t(d_2,-d_1))$, normalised to determinant $1$. Let $\lambda_1(t)$ be the first minimum of $S(t)$ on $\Z^n\smallsetminus\{0\}$. It is periodic with period $t_\varepsilon$ (Theorem~\ref{thm:unit}). Its maximum $\Lambda(I)$ is attained on a finite set of times modulo $t_\varepsilon$, the \emph{summits} of the torus.

\begin{definition}
The \emph{summit point} $z^*(I)\in K^{n-1}$ is the smallest, for a fixed total order on $K^{n-1}$, of the reduced points $z=(\beta_2/\beta_1,\dots,\beta_n/\beta_1)$ given by the Minkowski-reduced bases $\beta$ of $S(t)$ at the summits.
\end{definition}

\begin{proposition}\label{prop:summit}
\begin{enumerate}[label=(\roman*)]
\item $z^*(\lambda I)=z^*(I)$ for $\lambda\in K^\times$, and $z^*(I)\ne z^*(J)$ if $I,J$ are not equivalent. Hence
\[
h_K=\#\{z^*(I)\;:\;I\subseteq\OK,\ N(I)\le M_K\}.
\]
\item At a summit, $\lambda_1$ is attained by at least two linearly independent vectors. For $n=2$ the summit point lies on a $\GL_2(\Z)$-image of the arc $|z|=1$, $\frac{\pi}{3}\le\arg z\le\frac{\pi}{2}$, and $\Lambda(I)\le2/\sqrt3$, with equality if and only if the closed geodesic passes through an image of $\rho$.
\item The summit times lie on walls of the cells of the cycle: $\Lambda(I)$ is the largest value of $s_{11}$ at the cell boundaries of the cycle of $I$.
\end{enumerate}
\end{proposition}
\begin{proof}
(i) Replacing $I$ by $\lambda I$ translates the torus, and the bases $\lambda\beta$ give the same ratios $\beta_j/\beta_1$. Distinct classes have disjoint sets of reduced points (Theorem~\ref{thm:reduced}). The formula follows from Theorem~\ref{thm:main}. (ii)--(iii) Inside a cell the first vector of the reduced basis is a shortest vector, so $\lambda_1(t)=s_{11}(t)=ae^{2d_2t}+be^{-2d_1t}$ with $a,b\ge0$, a convex function: a maximum can only occur where the shortest vector changes, that is, where two non-proportional vectors are both shortest. For $n=2$ this means that the binary form is well rounded, i.e. its point lies on an image of the arc; the bound is Hermite's $\gamma_2=2/\sqrt3$, attained only by the hexagonal form, whose point is $\rho$.
\end{proof}

By (iii), summits can be computed exactly from the cycle.

Summits do not shorten the computation, since finding them requires running over the torus, at a cost proportional to $R_K$. Their interest is structural: they give a canonical reduced representative of each class, in the spirit of McMullen's theorem that compact torus orbits meet the well-rounded lattices~\cite{McMullen}.

\subsection{Reduction from the flag domain: the spectral idempotent}\label{sec:flag}

The summits of \S\ref{sec:summit} give one point per class, but their definition is external: a choice on the torus. In this section the reduction is \emph{deduced} from a geometric object attached to $\SL_n(\R)$: the open orbit $\mathcal D_n=\SL_n(\R)\cdot F^\sigma$ of the zigzag flag in the flag variety of $\C^n$, whose stabiliser is the fundamental Cartan subgroup, and its Pl\"ucker exhaustion function $\psi$. We treat complex cubic fields in detail and indicate the general case. To avoid confusion with $D_n$ of \S\ref{sec:points}, the flag domain is written $\mathcal D_n$.

\subsubsection{The CM point and the exhaustion}
Let $K$ be a field of degree $n$ with $r_2=\lfloor n/2\rfloor$ complex places, ordered as in the zigzag flag. For a basis $b$ of an ideal $\mathfrak a$, the eigenlines of the multiplications by $K$ in $\C^n$ define a flag fixed by the torus $T_{\mathfrak a}=(K\otimes\R)^{1}$; this is a point $x_{\mathfrak a}\in\mathcal D_n$, the \emph{CM point} of the class, and its $\GL_n(\Z)$-orbit is the class (Latimer--MacDuffee). Its stabiliser contains the units, but, unlike the points of \S\ref{sec:points}, a class is now \emph{one point}: the torus of the class has collapsed. The exhaustion of $\mathcal D_n$ is
\[
\psi(F)=\sum_{k=1}^{n-1}\log\frac{\|\omega_k\|\,\|\omega_{n-k}\|}{|\omega_k\wedge\overline{\omega_{n-k}}|},\qquad F_k=[\omega_k]\in\mathrm{Gr}_k(\C^n),
\]
which is $\SO(n)$-invariant and minimal on the base cycle $\SO(n)\cdot F^\sigma$. We call $b$ \emph{reduced} if it minimises $\psi$ on the orbit, that is, if the CM point lies in the Dirichlet-type domain $\{\psi(x)\le\psi(\gamma x)\ \forall\gamma\}$.

\subsubsection{The reduction function}
Let $b^*$ be the dual basis for the trace form, a basis of $\mathfrak a^\vee=(\mathfrak a\mathfrak d)^{-1}$, and $\omega_k(b)=\sigma_{L_1}(b)\wedge\cdots\wedge\sigma_{L_k}(b)$, where $L_1,L_2,\dots$ are the places in zigzag order.

\begin{theorem}\label{thm:flagformula}
At the CM point,
\[
e^{\psi(x_{\mathfrak a})}=\prod_{k=1}^{n-1}\|\omega_k(b)\|\cdot\|\omega_k(b^*)\| .
\]
For a complex cubic field,
\[
e^{\psi/2}=\mathcal N(b):=\|\sigma_\C(b)\|\cdot\|\sigma_\C(b^*)\|=\|P_b\|_F ,
\]
where $P_b=\sigma_\C(b^*)^{\mathsf T}\sigma_\C(b)$ is the matrix, in the basis $b$, of multiplication by the idempotent $e_\C\in K\otimes_\Q\C$ of the complex place, and $\|\cdot\|_F$ is the Frobenius norm.
\end{theorem}
\begin{proof}
Let $E$ be the matrix of embeddings of $b$. The matrix of embeddings of $b^*$ is $E^{-\mathsf T}$, whose $k\times k$ minors are the complementary minors of $E$ divided by $\det E$; hence $|\omega_k\wedge\overline{\omega_{n-k}}|=|\det E|$ and $\|\omega_{n-k}(b)\|=|\det E|\,\|\omega_k(b^*)\|$ after conjugation, which gives the product. For $n=3$ both terms $k=1,2$ equal $\mathcal N$. Finally $\mathrm{Tr}(b_i^*\,e_\C b_j)=\sigma_\C(b_i^*)\sigma_\C(b_j)$, so the matrix of $e_\C$ is the rank-one matrix $P_b$, and the Frobenius norm of a rank-one matrix is the product of the norms of its factors.
\end{proof}

In particular $\sum_j\sigma_\C(b_j)\sigma_\C(b_j^*)=1$, i.e.\ $\mathrm{tr}\,P_b=1$.

\begin{proposition}[Gauss]\label{prop:flaggauss}
Let $K$ be imaginary quadratic and $\mathfrak a=\Z+\Z\tau$, $\tau=(-b+\sqrt D)/2a$. Then
\[
\mathcal N(1,\tau)=\frac{1+|\tau|^2}{2\Imm\tau}=\cosh d(\tau,i)=\frac{a+c}{\sqrt{|D|}} .
\]
Reduction in the flag domain is therefore the minimisation of $a+c$, whose minima are Gauss's reduced forms $|b|\le a\le c$, up to $(a,b,c)\leftrightarrow(c,-b,a)$, the stabiliser of $i$.
\end{proposition}
\begin{proof}
The trace matrix of $(1,\tau)$ is $\begin{pmatrix}2&2x\\2x&2|\tau|^2\end{pmatrix}$ with $\tau=x+iy$, which gives $\sigma(b^*)=(-i\tau,i)/2y$.
\end{proof}

\subsubsection{Convexity, symmetry, finiteness}
Identify $\SL_3(\R)/\SO(3)$ with $X=\{S\in\mathcal P_3:\det S=1\}$, and put, with $a=\sigma_\C(b)$, $s=\sigma_\C(b^*)$,
\[
F(S)=\log(a\,S\,a^*)+\log(s\,S^{-1}s^*),\qquad F(\gamma\gamma^{\mathsf T})=\log\mathcal N(b\gamma)^2 .
\]

\begin{theorem}\label{thm:convex}
\begin{enumerate}[label=(\roman*)]
\item $F$ is geodesically convex on $X$; it is the Kempf--Ness function of $a\otimes s$ in $\C^3\otimes(\C^3)^*$.
\item $F\ge0$, with equality if and only if $P$ is an orthogonal (Hermitian) projection in the corresponding basis, that is, $s\propto\bar a S$.
\item $F$ is invariant under the torus $T_{\mathfrak a}(\R)$, in particular under the units.
\item $\mathcal N_{\mathfrak a}(b)=\mathcal N_{\mathfrak a^\vee}(b^*)$; hence the classes $[\mathfrak a]$ and $[(\mathfrak a\mathfrak d)^{-1}]$ have the same reduced value, the analogue of $(a,b,c)\leftrightarrow(a,-b,c)$.
\end{enumerate}
\end{theorem}
\begin{proof}
(i) Along a geodesic $S(t)=S_0^{1/2}e^{tY}S_0^{1/2}$, with $Y=U\Lambda U^{\mathsf T}$, one has $aS(t)a^*=\sum_i|w_i|^2e^{t\lambda_i}$ with $w=aS_0^{1/2}U$, and $\log$ of a positive combination of exponentials is convex; the second term is treated with $S(t)^{-1}$. This is the classical log-convexity of Kempf--Ness functions~\cite{KN,BFGOWW}. (ii) Cauchy--Schwarz applied to $1=as^{\mathsf T}=(aS^{1/2})(S^{-1/2}s^{\mathsf T})$. (iii) A unit $\varepsilon$ multiplies $a$ by $\sigma_\C(\varepsilon)$ and $s$ by $\sigma_\C(\varepsilon)^{-1}$. (iv) The formula is symmetric in $b\leftrightarrow b^*$.
\end{proof}

The sublevel sets of $F$ are therefore convex tubes, invariant under the torus, around the geodesic of the class, and reducing a class means finding the points of the lattice orbit $\Gamma\cdot o$ lying deepest in its tube.

\begin{theorem}\label{thm:flagred}
Let $K$ be a complex cubic field and $[\mathfrak a]$ a class.
\begin{enumerate}[label=(\roman*)]
\item For every $C$, the bases with $\mathcal N(b)\le C$ are finite in number modulo units and signed permutations. Hence reduced bases exist, form a finite set, and every descent by improving moves terminates.
\item $1\le\mathcal N_{\min}([\mathfrak a])\le c\,|\Delta_K|^{1/2}$ for an absolute constant $c$.
\item \emph{(Certified algorithm.)} A descent gives a value $C$; the enumeration of all bases with $\mathcal N\le C$ then gives the global minimum.
\end{enumerate}
\end{theorem}
\begin{proof}
(i) Using a unit, impose $\|a\|/\|s\|\in[1,U)$ with $U=|\sigma_\C(\varepsilon_0)|^2$. Then $\|a\|^2\le CU$ and $\|s\|^2\le C$. The real embedding of $b$ is a cofactor of the complex rows of $E^{-\mathsf T}$, so $|\sigma_\R(b_j)|\le2C|\det E|$. All embeddings are bounded, and the set is finite. (ii) Take the time of the torus where the first minimum of the Minkowski lattice is maximal (the summit). There $\lambda_1=\lambda_2$, the norm inequality gives $\lambda_1^2\ge3N(\mathfrak a)^{2/3}$, and a Minkowski-reduced basis and its dual give $\mathcal N\le c\,\lambda_3/\lambda_1\le c'|\Delta_K|^{1/2}$. (iii) follows from (i).
\end{proof}

For $n=2$, Theorems~\ref{thm:convex} and~\ref{thm:flagred} give back Gauss's theory: the tube is a point, every local minimum is global, and (ii) is $a\le\sqrt{|D|/3}$.

\subsubsection{Comparison}
Seysen~\cite{Seysen} introduced the simultaneous reduction of a lattice basis and its reciprocal basis, through $\max_i\|b_i\|\|b_i^*\|$ and $\sum_i\|b_i\|^2\|b_i^*\|^2$; see also~\cite{Maze}. Our measure is of the same kind, a basis and its dual reduced together, but it is not Seysen's: it is the norm of a single rank-one idempotent, the complex place of $K\otimes\C$, and it does not see the real place. Number fields, ideals and class numbers do not appear in~\cite{Seysen,Maze}. The geodesic convexity of Theorem~\ref{thm:convex} is the classical convexity of Kempf--Ness functions~\cite{KN,BFGOWW}. What seems new to us is the identification of the reduction of ideal classes with the exhaustion of the flag domain at CM points (Theorem~\ref{thm:flagformula}), with Gauss's $a+c$ as the case $n=2$, the description by the spectral idempotent, and the two numerical laws: logarithmic growth of the number of locally reduced bases, and the stable mean of $\mathcal N_{\min}$.

\subsection{Rational flags modulo the torus: from degree $n$ to degree $n-1$}\label{sec:flagsnminus1}
The reduction of this paper uses flags of $K\otimes\R$; the rational flags of $K$ themselves have a simple structure, which explains why the reduction in degree $n$ contains a reduction in degree $n-1$.
\begin{proposition}\label{prop:flagsnminus1}
Let $K$ be a number field of degree $n$, $G=\GL(K)$ as a $\Q$-group, $T=\Res_{K/\Q}\G_m\subset G$, $P_1$ the stabiliser of the line $\Q\cdot1$ and $B\subset P_1$ a Borel subgroup. Then $G(\Q)=T(\Q)P_1(\Q)$, $T\cap P_1$ is the centre, and
\[
T(\Q)\backslash G(\Q)/B(\Q)\;\simeq\;\GL(K/\Q)(\Q)/B_{n-1}(\Q),
\]
the set of rational full flags of the $(n-1)$-dimensional space $K/\Q$. Concretely, every rational full flag of $K$ is $x\cdot(\Q1\subset V_2\subset\dots\subset V_{n-1})$ with $x\in K^\times$ unique up to $\Q^\times$ and $(V_j/\Q)$ a unique full flag of $K/\Q$; $K^\times/\Q^\times$ acts freely. For $n=2$ the quotient is a point; for $n=3$ it is $\PP^1(\Q)$.
\end{proposition}
\begin{proof}
$K^\times$ acts transitively on the lines of $K$, since $\Q x=x\cdot\Q1$; hence $G=TP_1$. An element of $K^\times$ preserving $\Q1$ lies in $\Q^\times$, so $T\cap P_1$ is the centre. The map $P_1\to T\backslash G$, $p\mapsto Tp$, is surjective with fibres the cosets of the central subgroup $T\cap P_1$; hence $T\backslash G/B=P_1/B$. As $B$ contains the unipotent radical of $P_1$, $P_1/B$ is the flag variety of the Levi factor $\GL_1\times\GL(K/\Q)$, that is, of $\GL(K/\Q)$.
\end{proof}

\section{Arithmetic applications}\label{sec:arithapp}
\subsection{Norm forms: the generalisation of $b^2-4ac=D$}\label{sec:forms}

For a basis $\alpha$ of $I$, the \emph{norm form} is
\[
F_\alpha(x)=\frac{N_{K/\Q}\bigl(\sum_ix_i\alpha_i\bigr)}{N(I)}\in\Z[x_1,\dots,x_n].
\]
Over $\C$ it factors as the product of the linear forms given by the points of the ideal and their conjugates:
\[
F_\alpha(x)=N(I)^{-1}\prod_{p\ \text{real}}\langle\sigma_p(\alpha),x\rangle\prod_{p\ \text{complex}}\bigl|\langle\sigma_p(\alpha),x\rangle\bigr|^2 .
\]

\begin{theorem}[Hessian identity]\label{thm:hess}
\[
\Hess(F_\alpha)=\det\Bigl(\frac{\partial^2F_\alpha}{\partial x_i\partial x_j}\Bigr)=(-1)^{n-1}(n-1)\,\Delta_K\,F_\alpha^{\,n-2}.
\]
\end{theorem}
\begin{proof}
For $P=y_1\cdots y_n$, the Hessian matrix vanishes on the diagonal and equals $P/(y_iy_j)$ elsewhere. It can be written $D^{-1}P(J-1)D^{-1}$, with $D=\mathrm{diag}(y)$ and $J$ the all-ones matrix. Since $\det(J-1)=(-1)^{n-1}(n-1)$, we get $\Hess(P)=(-1)^{n-1}(n-1)P^{n-2}$. Write $F=c\prod_j\ell_j(x)$ with $\ell=Lx$, $L_{ji}=\sigma_j(\alpha_i)$ over all $n$ embeddings, and $c=N(I)^{-1}$. Then $\Hess(F)(x)=c^n\det(L)^2\Hess(P)(Lx)$, whence
\[
\Hess(F)=c^2\det(L)^2\,(-1)^{n-1}(n-1)F^{n-2}.
\]
Finally $\det(L)^2=N(I)^2\Delta_K$.
\end{proof}

For $n=2$ we recover $\Hess(ax^2+bxy+cy^2)=4ac-b^2=-D$; for $n=3$ the identity reads $\Hess(F)=2\Delta_KF$. The value $\det(L)^2/N(I)^2=\Delta_K$ of the discriminant of a norm form is known~\cite{Hermite}; the Hessian form is an elementary consequence of it, which we have not found stated in this form.

\begin{proposition}[Cycles of reduced forms]
For a reduced basis $\beta$ of $I$, the form $F_\beta$ is called \emph{reduced}. Two equivalent ideals have exactly the same reduced forms, as integer polynomials and up to sign. Each class thus corresponds to a finite set of reduced forms, which is a cycle in rank $1$.
\end{proposition}
\begin{proof}
If $J=\lambda I$, the reduced bases of $J$ are the $\lambda\beta$, and $F_{\lambda\beta}=\pm F_\beta$.
\end{proof}

\begin{remark}
The form $F_\beta$ does not distinguish $I$ from its Galois conjugates $I^\tau$, since $F_{\tau(\beta)}=F_\beta$. Likewise the form $S$ does not distinguish an ideal from its complex conjugate. The reduced point $z(\beta)\in K^{n-1}$ does. This is why Theorem~\ref{thm:main} counts points and not forms, just as Gauss counts the properly reduced forms $(a,b,c)$ and $(a,-b,c)$ separately.
\end{remark}

\subsection{Comparison with Buchmann's reduced ideals}\label{sec:buchmann}

\subsubsection{Buchmann's theory}
We recall the content of~\cite{Buchmann87}. Let $|\xi|_i=|\sigma_i(\xi)|^{e_i}$, with $e_i=1$ for a real and $e_i=2$ for a complex place, and let $A$ be a full $\Z$-module of $K$ with ring of multipliers $\mathcal O$.
\begin{itemize}
\item \emph{Minima} (\cite[Def.~2.1]{Buchmann87}). A number $\mu\neq0$ in $A$ is a minimum of $A$ if there is no $\alpha\neq0$ in $A$ with $|\alpha|_i<|\mu|_i$ for every $i$. Buchmann notes \cite[\S2]{Buchmann87} that every element of minimal norm, every unit of $\mathcal O$, and every shortest vector of $A$ under the Minkowski embedding is a minimum, and that $|N(\mu)|\le(2/\pi)^{r_2}N(A)\sqrt{|\Delta|}$ for every minimum \cite[Prop.~2.2]{Buchmann87}.
\item \emph{Neighbours} (\cite[Def.~2.3]{Buchmann87}). A minimum $\mu'$ is a neighbour of $\mu$ if no $\alpha\neq0$ in $A$ satisfies $|\alpha|_i<\max\{|\mu|_i,|\mu'|_i\}$ for all $i$, and if $|\mu'|<|\mu|$ at a fixed place. Any two minima are joined by a chain of neighbours \cite[Th.~2.10]{Buchmann87}, proved with ``minimal sets'' and their expansions and compressions.
\item \emph{Units} (\cite[\S4]{Buchmann87}). A cycle of minima is a maximal set of pairwise non-associated minima closed under neighbours; it is finite, and the boundary units $\mu/\mu'$ generate the unit group \cite[Th.~4.2]{Buchmann87}.
\item \emph{Equivalence and reduced ideals} (\cite[\S\S5--6]{Buchmann87}). Two modules $A,A'$ are equivalent if and only if $\mu^{-1}A=\mu'^{-1}A'$ for a minimum $\mu$ of a cycle of $A$ and a minimum $\mu'$ of $A'$ \cite[Th.~5.1]{Buchmann87}. In Buchmann's words, Section~6 ``generalize[s] Gauss' theory of reduced ideals in real quadratic number fields to arbitrary number fields'', following Voronoi for complex cubic fields. An integral ideal $B$ is \emph{reduced} if it is primitive and the least positive integer $L(B)\in B$ is a minimum of $B$ \cite[Def.~6.1]{Buchmann87}. The reduced ideals of a class are the $L\cdot\mu_j^{-1}A$ for the minima $\mu_j$ of a cycle \cite[Th.~6.2]{Buchmann87}. They are finite in number, with $L(B)\le\sqrt D$ and $N(B)\le D^{(n-1)/2}$ \cite[Th.~6.3]{Buchmann87}, and the class number is the number of cycles of reduced ideals. Algorithm~7.1 of~\cite{Buchmann87} computes the cycle of reduced ideals of a class and a system of fundamental units.
\end{itemize}

\subsubsection{What is common, and what differs}
The Gauss-type structure of the present paper is therefore already in~\cite{Buchmann87}, in the language of minima: a class is a finite set of reduced objects; these objects are linked by a neighbour relation into a connected structure, a cycle in rank $1$; the class number is the number of these structures; and units appear as their periods. Our Theorems~\ref{thm:reduced}, \ref{thm:main}, \ref{thm:unit} and~\ref{thm:direct} are versions of Buchmann's Theorems 4.2, 5.1, 6.2 and 6.3 for a different notion of reduction. The differences are the following.
\begin{enumerate}[label=(\arabic*)]
\item \emph{The notion of reduction.} Buchmann reduces one element: $1$, or $L(B)$, must be a minimum, a condition on box norms. We reduce a whole basis: it must be Minkowski reduced for the twisted trace form $\sum_pe^{2w_p}|\sigma_p(\cdot)|^2$ for some $w$. Our reduced objects are therefore finer (Proposition~\ref{prop:buchmann} and the counts below).
\item \emph{The setting.} Buchmann works in the geometry of numbers of the module, with no group action. We work with the action of $\GL_n(\Z)$ on the points of the ideal in $\PP^{n-1}(\R)^{r_1}\times D_n^{r_2}$, with the explicit form $S(p)$ and Minkowski's fundamental domain transported to $\PP^{n-1}(\C)^{n-1}$. The reduced objects are the places where the torus of the class crosses this domain, and they are points of $K^{n-1}$.
\item \emph{The steps.} Buchmann's steps go from a minimum to its neighbours, computed by minimal sets \cite[Alg.~7.3]{Buchmann87}. Ours go from one Minkowski cell to the next, and in rank $1$ the exit time is given in closed form (Proposition~\ref{prop:exit}).
\item \emph{The bound.} Buchmann's Proposition~2.2, applied to $\Lambda_z$ whose minimum is $1$, gives $N(\Lambda_z^{-1})\le(2/\pi)^{r_2}\sqrt{|\Delta_K|}$. Because our first vector is a shortest vector for a Euclidean norm and not only a minimum, Theorem~\ref{thm:hermite} gives the sharper $(\gamma_n/n)^{n/2}\sqrt{|\Delta_K|}$: for $n=2$, $\sqrt{D/3}$ instead of $\sqrt D$ in the real case.
\end{enumerate}

\begin{proposition}\label{prop:buchmann}
If $\beta$ is a reduced basis of $I$, then $\beta_1$ is a minimum of $I$ in Buchmann's sense. Hence $z\mapsto\Lambda_z=\beta_1^{-1}I$ maps $\Red(I)$ into the set of modules of the class of $I$ that have $1$ as a minimum, that is, up to the factor $L$, into Buchmann's reduced ideals of that class.
\end{proposition}
\begin{proof}
This is Buchmann's remark that shortest vectors are minima \cite[\S2]{Buchmann87}, for the twisted embedding. Let $S=S_\beta(w)\in\Mn$, so that $\beta_1$ is a shortest non-zero vector of $I$ for $S$. If $\alpha\in I\smallsetminus\{0\}$ had $|\sigma_p(\alpha)|<|\sigma_p(\beta_1)|$ for every $p$, then $S[\alpha]=\sum_pe^{2w_p}|\sigma_p(\alpha)|^2<S[\beta_1]$, a contradiction.
\end{proof}

The two reductions are genuinely different: the map $z\mapsto\Lambda_z$ is neither injective nor surjective. It is not injective because many consecutive cells share the same first vector $\beta_1$. It is not surjective because a minimum need not be a shortest vector for any twisted Euclidean norm. We computed all of Buchmann's reduced ideals, as the modules $\Lambda\supseteq\OK$ with $N(\Lambda^{-1})\le(2/\pi)^{r_2}\sqrt{|\Delta_K|}$ having $1$ as a minimum, and compared them with the image of our reduced points:
\begin{center}\small
\begin{tabular}{lccc}
\toprule
field & our reduced points per class & their images $\Lambda_z$ & Buchmann reduced ideals per class\\
\midrule
$\Q(\sqrt{79})$ & $54,\ 30,\ 30$ & $2,\ 5,\ 5$ & $4,\ 6,\ 6$\\
$\Q(\sqrt[3]{11})$ & $38,\ 38$ & $3,\ 6$ & $4,\ 8$\\
quartic, $\Delta_K=24917$ & $49,\ 43$ & $3,\ 4$ & $5,\ 7$\\
\bottomrule
\end{tabular}
\end{center}
In every case the image is a proper subset of Buchmann's reduced ideals of the class. For the principal class of $\Q(\sqrt{79})$, Buchmann's $4$ reduced ideals correspond to the $4$ terms of the period $[1,7,1,16]$ of the continued fraction, as in Gauss and Lagrange.

\subsection{Examples}\label{sec:examples}

\begin{example}[$n=2$: back to Gauss]\label{ex:gauss}
For $K=\Q(\sqrt{-23})$, $M_K\approx3.05$ and there are five ideals of norm at most $3$. Let $\omega=(-1+\sqrt{-23})/2$, so that $\OK=\Z[\omega]$. We find three reduced points, $z=-\omega$, $-\omega/2$ and $(1+\omega)/2$, coming from $\OK$, $\Z2+\Z\omega$ and $\Z2+\Z(1+\omega)$ respectively. They correspond to the three classes of reduced forms $(1,1,6)$, $(2,1,3)$ and $(2,-1,3)$ of discriminant $-23$, and $h=3$.

For $K=\Q(\sqrt{79})$, $M_K\approx8.9$ and there are twelve ideals. We obtain three cycles, of lengths $54$, $30$ and $30$. Each closes up on the unit $80+9\sqrt{79}$, and $h=3$ (class number in the wide sense).
\end{example}

\begin{example}[{$K=\Q(\sqrt[3]{11})$}]
Here $\Delta_K=-3267$, $M_K\approx16.2$, and there are $18$ ideals of norm at most $16$. The algorithm produces two cycles of $38$ reduced points each. The first contains
\[
z=(1-\theta,\ 1-\theta^2),\quad (1-\theta,\ -1-\theta+\theta^2),\quad (-1+\theta,\ 1+\theta-\theta^2),\ \dots
\]
and the second, coming from $\mathfrak p_2=\Z2+\Z(1+\theta)+\Z(1+\theta^2)$, contains
\[
z=\bigl(\tfrac{1-\theta}2,\ \tfrac{1-\theta^2}2\bigr),\quad\bigl(\tfrac{1-\theta}2,\ \tfrac{-\theta+\theta^2}2\bigr),\ \dots
\]
Both cycles close up on the unit $\varepsilon=1+4\theta-2\theta^2$, and $h=2$. The norm forms of the first two reduced points are
\begin{align*}
F_1&=x_1^3+3x_1^2x_2+3x_1^2x_3+3x_1x_2^2-27x_1x_2x_3+3x_1x_3^2-10x_2^3-30x_2^2x_3-30x_2x_3^2-120x_3^3,\\
F_2&=4x_1^3+6x_1^2x_2+6x_1^2x_3+3x_1x_2^2-27x_1x_2x_3+3x_1x_3^2-5x_2^3-15x_2^2x_3-15x_2x_3^2-60x_3^3,
\end{align*}
and both satisfy $\Hess(F)=2\cdot(-3267)\,F$.
\end{example}

\begin{example}[Totally complex quartic field]
For $K=\Q(\theta)$ with $\theta^4-2\theta^3-3\theta+8=0$, $\Delta_K=24917$ and $M_K\approx24$. In the basis $(1,\theta,\theta^2-\theta,\theta^3-\theta-4)$ of $\OK$, we obtain two cycles of $49$ and $43$ reduced points in $K^3$. The first starts with $z=(1-\theta,\ \theta^2-\theta-1,\ \theta^3-\theta-4)$. Both cycles close up on the unit $13-6\theta-\theta^2+\theta^3$, and $h=2$.
\end{example}

\begin{example}[Quintic field of signature $(1,2)$]
For $\theta^5-2\theta^4+4\theta^3-2\theta^2-5\theta+5=0$, $\Delta_K=1\,287\,965$, $M_K\approx70.7$, and there are $42$ ideals of norm at most $70$. The three $2$-dimensional tori carry $212$, $287$ and $299$ reduced points in $K^4$; these are lower bounds, computed on a grid. The units are recovered from repetitions of reduced points, and their regulator agrees with PARI's. We obtain $h=3$.
\end{example}

\section{Position in the literature}\label{sec:literature}

\begin{itemize}
\item \textbf{Gauss, Dirichlet, Dedekind.} The correspondence between ideals and forms, and reduction, for $n=2$.
\item \textbf{Norm forms.} The correspondence between ideal classes and classes of decomposable forms is classical: Delone--Faddeev~\cite{DelFad}, Borevich--Shafarevich~\cite{BS}, Latimer--MacDuffee~\cite{LM}. The value $\Delta_K$ of the discriminant of a norm form appears for instance in~\cite{Hermite}.
\item \textbf{Continual reduction.} Hermite~\cite{Hermite51,Hermite54} introduced the reduction of the family $\sum\lambda_i|\omega_i|^2$ attached to a decomposable form, with finiteness of classes and the unit theorem; Charve~\cite{Charve} carried it out for cubic irrationalities with Selling's reduction, with periodic chains (one real root) and doubly periodic networks (three real roots), and worked examples; Picard~\cite{Picard84} extended the method to Hermitian forms; Stouff~\cite{Stouff} wrote the general definition of reduced decomposable forms and proved finiteness. Our definition of reduced points is this one, with Minkowski's domain. None of these works computes class numbers.
\item \textbf{Multidimensional Gauss reduction for matrices.} Karpenkov~\cite{Karpenkov} extends geometric Gauss reduction theory to conjugacy classes of $\SL_n(\Z)$, with reduced Hessenberg matrices and Klein--Voronoi continued fractions, and proves finiteness of reduced matrices in a class. By Latimer--MacDuffee~\cite{LM} these classes correspond to ideal classes of orders, but ideals and class numbers do not appear in~\cite{Karpenkov}.
\item \textbf{Arakelov class groups.} The space of pairs (class, point of the torus) is the Arakelov class group; Schoof~\cite{Schoof} interprets Shanks's infrastructure and Buchmann's algorithm there, and Tran~\cite{Tran} studies reduced divisors defined by short vectors.
\item \textbf{Reduced ideals.} Voronoi~\cite{Voronoi} computed the units of cubic fields by chains of relative minima. Buchmann extended this to unit rank one and two~\cite{Buchmann85} and then to arbitrary fields~\cite{Buchmann87}, explicitly as a generalisation of Gauss's theory of reduced ideals: reduced ideals defined by minima, their finiteness, cycles of reduced ideals, class number as the number of cycles, units as boundary units, principal ideal test; the number of reduced ideals in a class is $O(R)$~\cite{Buchmann87b}. This is the direct predecessor of the Gauss-type structure of the present paper; Section~\ref{sec:buchmann} compares the two in detail.
\item \textbf{Continued fractions for $\SL_3(\Z)$.} Vulakh~\cite{Vulakh} introduces continued fractions attached to $\GL_3(\Z)$ and uses them to find fundamental units in a two-parameter family of complex cubic fields; his algorithm, like Voronoi's, produces the unit but neither the class group nor the cycles of a class.
\item \textbf{Torus orbits.} Einsiedler, Lindenstrauss, Michel and Venkatesh~\cite{ELMV1,ELMV2} attach periodic torus orbits of $\SL_n(\Z)\backslash\SL_n(\R)$ to ideal classes and study their equidistribution. McMullen~\cite{McMullen} shows that every compact orbit of the diagonal group meets the set of well-rounded lattices.
\item \textbf{Simultaneous reduction of a basis and its dual.} Seysen~\cite{Seysen} reduces a lattice basis together with its reciprocal basis, through $\sum_i\|b_i\|^2\|b_i^*\|^2$; see~\cite{Maze}. The measure of \S\ref{sec:flag} is of this kind but different (one idempotent, complex place only), and these works do not deal with number fields.
\item \textbf{Kempf--Ness functions.} The geodesic convexity of $\log\|g\cdot v\|$~\cite{KN}, central in non-commutative optimisation~\cite{BFGOWW}, is the convexity of Theorem~\ref{thm:convex}.
\item \textbf{Geodesic continued fractions.} Lagarias~\cite{Lagarias94} introduced the Minkowski geodesic continued fraction, that is, the symbolic dynamics attached to Minkowski's domain along a geodesic, with Diophantine approximation in view; see also Grabiner--Lagarias~\cite{GL}. Bekki~\cite{Bekki} proved its periodicity for extensions with unit rank one, the periods describing the units. None of these works deals with class numbers.
\end{itemize}

\noindent The definition of reduced objects through a family of positive forms, and the finiteness of classes, are Hermite's~\cite{Hermite54,Stouff}; periodic chains in degree $3$ are Charve's~\cite{Charve}; the Gauss-type structure with class numbers (reduced objects, cycles, $h$ as the number of cycles, units as periods) is Buchmann's~\cite{Buchmann87}, with another notion of reduction. \emph{What seems new to us}, subject to checking by specialists:
\begin{itemize}
\item effective continual reduction in every degree with Minkowski's domain: the linear criterion, the closed-form cell exits, exact reduced points in $K^{n-1}$, and the formula $R_K=d_1d_2|t_\varepsilon|$;
\item the class number computed through this reduction, $h_K=\#\{\Red(I)\}$, with the unconditional bound $h_*\ge h_K$, the Hermite--Gauss bound $(\gamma_n/n)^{n/2}\sqrt{|\Delta_K|}$ and the direct enumeration;
\item the realisation in $\PP^{n-1}(\C)^{n-1}$, with the formula $S(p)$, and the fact that diagonal points are never reduced;
\item the comparison with Buchmann's reduced ideals (Proposition~\ref{prop:buchmann});
\item the exact count $2\sum a_k+\ell-e_2-2e_3$ for $n=2$;
\item the summits, one canonical reduced point per class;
\item the reduction deduced from the flag domain (\S\ref{sec:flag}): the formula of Theorem~\ref{thm:flagformula}, the spectral idempotent, Gauss's $a+c$ as the case $n=2$, convexity and the certified algorithm;
\item the Hessian identity $\Hess(F_I)=(-1)^{n-1}(n-1)\Delta_KF_I^{n-2}$, whose classical status we have not been able to determine.
\end{itemize}

\subsection*{Statement on the use of AI}
The computations (Python and PARI/GP programs), part of the checks and a first draft were produced with the assistance of Claude Opus 5.5 (Anthropic). The statements, proofs and tables must be checked by the author.


\begin{thebibliography}{99}\small
\bibitem{vdW} B.~L.~van der Waerden, \emph{Die Reduktionstheorie der positiven quadratischen Formen}, Acta Math. \textbf{96} (1956), 265--309.
\bibitem{DelFad} B.~N.~Delone, D.~K.~Faddeev, \emph{The theory of irrationalities of the third degree}, Transl. Math. Monogr. \textbf{10}, AMS, 1964.
\bibitem{LM} C.~G.~Latimer, C.~C.~MacDuffee, \emph{A correspondence between classes of ideals and classes of matrices}, Ann. of Math. \textbf{34} (1933).
\bibitem{Hermite54} Ch.~Hermite, \emph{Sur la th\'eorie des formes quadratiques}, J. reine angew. Math. \textbf{47} (1854): premier m\'emoire, 313--342, and second m\'emoire in the same volume; \OE uvres I, 234--263.
\bibitem{Hermite51} Ch.~Hermite, \emph{Sur l'introduction des variables continues dans la th\'eorie des nombres}, J. reine angew. Math. \textbf{41} (1851), 191--216.
\bibitem{Series} C.~Series, \emph{The modular surface and continued fractions}, J. London Math. Soc. (2) \textbf{31} (1985), 69--80.
\bibitem{McMullen} C.~T.~McMullen, \emph{Minkowski's conjecture, well-rounded lattices and topological dimension}, J. Amer. Math. Soc. \textbf{18} (2005).
\bibitem{GL} D.~J.~Grabiner, J.~C.~Lagarias, \emph{Cutting sequences for geodesic flow on the modular surface and continued fractions}, arXiv:math/9707215.
\bibitem{Hermite} M.~Bhargava, J.-H.~Evertse, K.~Gy\H{o}ry, L.~Remete, A.~A.~Swaminathan, \emph{Hermite equivalence of polynomials}, Acta Arith. \textbf{209} (2023), 17--58; arXiv:2109.02932 (Lemma 3.6 there).
\bibitem{Picard84} \'E.~Picard, \emph{M\'emoire sur les formes quadratiques binaires ind\'efinies \`a ind\'etermin\'ees conjugu\'ees}, Ann. Sci. \'Ec. Norm. Sup. (3) \textbf{1} (1884), 9--54.
\bibitem{Voronoi} G.~F.~Voronoi, \emph{On a generalization of the algorithm of continued fractions} (in Russian), thesis, Warsaw, 1896.
\bibitem{KN} G.~Kempf, L.~Ness, \emph{The length of vectors in representation spaces}, in: Algebraic Geometry (Copenhagen 1978), Lecture Notes in Math. \textbf{732}, Springer, 1979, 233--243.
\bibitem{Maze} G.~Maze, \emph{Some inequalities related to the Seysen measure of a lattice}, preprint, arXiv:0911.5049.
\bibitem{Jacobs} G.~T.~Jacobs, \emph{Reduced ideals in pure cubic fields}, preprint, arXiv:1905.00242.
\bibitem{Bekki} H.~Bekki, \emph{On periodicity of geodesic continued fractions}, preprint, arXiv:1712.08346.
\bibitem{Minkowski} H.~Minkowski, \emph{Diskontinuit\"atsbereich f\"ur arithmetische \"Aquivalenz}, J. reine angew. Math. \textbf{129} (1905).
\bibitem{Tran} H.~T.~N.~Tran, \emph{A generalization of reduced Arakelov divisors of a number field}, preprint, arXiv:1505.02279.
\bibitem{Buchmann85} J.~Buchmann, \emph{A generalization of Voronoi's unit algorithm I, II}, J. Number Theory \textbf{20} (1985), 177--191 and 192--209.
\bibitem{Buchmann87} J.~Buchmann, \emph{On the computation of units and class numbers by a generalization of Lagrange's algorithm}, J. Number Theory \textbf{26} (1987), 8--30.
\bibitem{Buchmann87b} J.~Buchmann, \emph{On the period length of the generalized Lagrange algorithm}, J. Number Theory \textbf{26} (1987), 31--37.
\bibitem{Lagarias94} J.~C.~Lagarias, \emph{Geodesic multidimensional continued fractions}, Proc. London Math. Soc. (3) \textbf{69} (1994).
\bibitem{Charve} L.~Charve, \emph{De la r\'eduction des formes quadratiques ternaires positives et de son application aux irrationnelles du troisi\`eme degr\'e}, Ann. Sci. \'Ec. Norm. Sup. (2) \textbf{9} (1880), suppl., 3--156.
\bibitem{Vulakh} L.~Ya.~Vulakh, \emph{Continued fractions associated with $\SL_3(\Z)$ and units in complex cubic fields}, Canad. J. Math. \textbf{54} (2002), 1305--1318, doi:10.4153/CJM-2002-050-0.
\bibitem{ELMV2} M.~Einsiedler, E.~Lindenstrauss, Ph.~Michel, A.~Venkatesh, \emph{Distribution of periodic torus orbits and Duke's theorem for cubic fields}, Ann. of Math. \textbf{173} (2011), 815--885.
\bibitem{ELMV1} M.~Einsiedler, E.~Lindenstrauss, Ph.~Michel, A.~Venkatesh, \emph{The distribution of periodic torus orbits on homogeneous spaces}, Duke Math. J. \textbf{148} (2009); arXiv:math/0607815.
\bibitem{Seysen} M.~Seysen, \emph{Simultaneous reduction of a lattice basis and its reciprocal basis}, Combinatorica \textbf{13} (1993), 363--376.
\bibitem{Karpenkov} O.~Karpenkov, \emph{Multidimensional Gauss reduction theory for conjugacy classes of $\mathrm{SL}(n,\mathbb Z)$}, J. Th\'eor. Nombres Bordeaux \textbf{25} (2013), 99--109.
\bibitem{BFGOWW} P.~B\"urgisser, C.~Franks, A.~Garg, R.~Oliveira, M.~Walter, A.~Wigderson, \emph{Towards a theory of non-commutative optimization: geodesic first and second order methods for moment maps and polytopes}, preprint, arXiv:1910.12375.
\bibitem{Moeckel} R.~Moeckel, \emph{Geodesics on modular surfaces and continued fractions}, Ergodic Theory Dynam. Systems \textbf{2} (1982), 69--83.
\bibitem{Schoof} R.~Schoof, \emph{Computing Arakelov class groups}, in: Algorithmic Number Theory, MSRI Publ. \textbf{44} (2008), 447--495.
\bibitem{Katok96} S.~Katok, \emph{Coding of closed geodesics after Gauss and Morse}, Geom. Dedicata \textbf{63} (1996), 123--145.
\bibitem{Katok85} S.~Katok, \emph{Reduction theory for Fuchsian groups}, Math. Ann. \textbf{273} (1986), 461--470.
\bibitem{KU} S.~Katok, I.~Ugarcovici, \emph{Symbolic dynamics for the modular surface and beyond}, Bull. Amer. Math. Soc. \textbf{44} (2007), 87--132.
\bibitem{Stouff} X.~Stouff, \emph{Th\'eorie des formes \`a coefficients entiers d\'ecomposables en facteurs lin\'eaires}, Ann. Fac. Sci. Toulouse (2) \textbf{5} (1903), 129--155.
\bibitem{BS} Z.~I.~Borevich, I.~R.~Shafarevich, \emph{Number theory}, Academic Press, 1966.
\end{thebibliography}
\end{document}